\documentclass[10pt]{amsart}
\usepackage[utf8]{inputenc}
\usepackage[english]{babel}
\usepackage{listings}
\usepackage{xcolor}

\lstdefinestyle{sage}{
    language=Python,
    basicstyle=\ttfamily\small,
    keywordstyle=\color{blue!65!black},
    commentstyle=\color{gray},
    stringstyle=\color{teal!70!black},
    numbers=left,
    numberstyle=\tiny\color{gray},
    numbersep=8pt,
    frame=single,
    rulecolor=\color{gray!40},
    breaklines=true,
    breakatwhitespace=false,
    columns=fullflexible,
    keepspaces=true,
    showstringspaces=false,
    tabsize=4,
    captionpos=b
}

\usepackage{amsmath,amssymb,latexsym,eucal}
\usepackage{mathtools}
\usepackage[OT1]{fontenc}
\usepackage{mathrsfs}

\usepackage{graphicx}
\usepackage{subcaption}
\usepackage{tikz}
\usepackage{tikz-cd}

\usepackage{soul}
\usepackage{csquotes}
\usepackage{setspace}
\usepackage{enumerate}
\usepackage{microtype}

\usepackage{pst-node}

\usepackage{thmtools}
\usepackage{thm-restate}
\usepackage{comment}

\usepackage[bottom]{footmisc}
\usepackage{todonotes}

\usepackage[style=alphabetic,backend=biber,maxbibnames=99]{biblatex}
\usepackage{hyperref}
\usepackage{cleveref}

\theoremstyle{plain}
\newtheorem{theorem}{Theorem}[section]

\newtheorem{lemma}[theorem]{Lemma}
\newtheorem{corollary}[theorem]{Corollary}

\newtheorem{proposition}[theorem]{Proposition}

\theoremstyle{definition}

\newtheorem{definition}[theorem]{Definition}
\newtheorem{example}[theorem]{Example}
\newtheorem{remark}[theorem]{Remark}

\makeatletter
\@addtoreset{question}{section}
\makeatother

\newcommand{\ZZ}{\mathbb{Z}}
\newcommand{\QQ}{\mathbb{Q}}
\newcommand{\RR}{\mathbb{R}}
\newcommand{\CC}{\mathbb{C}}
\newcommand{\OO}{\mathcal{O}}
\newcommand{\FF}{\mathbb{F}}
\newcommand{\PP}{\mathbb{P}}

\newcommand{\disc}{\operatorname{disc}}

\newcommand{\Cl}{\operatorname{Cl}}
\newcommand{\SL}{\operatorname{SL}}
\newcommand{\Pic}{\operatorname{Pic}}

\newcommand{\End}{\operatorname{End}}
\DeclareMathOperator{\trd}{trd}
\DeclareMathOperator{\nrd}{nrd}

\DeclareMathOperator{\Hom}{Hom}

\newcommand{\Gal}{\operatorname{Gal}}

\let\oldforall\forall
\renewcommand{\forall}{\, \oldforall \, }

\let\oldexist\exists
\renewcommand{\exists}{\: \oldexist \: }

\begin{document}
\title[Supersingular primes of degree-two $\QQ$-curves]{Supersingular Primes of Quadratic $\QQ$-Curves of Degree Two}

\author[C. Nguyen]{Chi Nguyen}
\begin{abstract}
We prove that every non-CM quadratic $\QQ$-curve of degree $2$ has infinitely many primes of good supersingular reduction with no hypothesis imposed on the reduction type of the curve at primes above $2$. The real quadratic case follows from Elkies' theorem; for imaginary quadratic fields we use auxiliary CM class polynomials on the Fricke quotient $X_0^+(2)$. The principal local difficulty is at $2$. By combining ramified CM deformation theory with explicit quaternionic constructions and ring class field splitting conditions, we obtain a dyadic norm condition for the auxiliary class-polynomial values. Hecke-character equidistribution and Hilbert reciprocity then yield the asserted infinitude.
\end{abstract}

\maketitle

\section{Introduction}
\label{sec:prime-2-supersingular}
\label{subsec:supersingular-prime-background}

It is conjectured that every elliptic curve over a number field has infinitely many primes of good supersingular reduction. Here a prime of good reduction is called supersingular if the reduced elliptic curve has no nontrivial geometric points of order equal to the residue characteristic, or equivalently if its formal group has height two \cite[Ch.~V, Thm.~3.1(a)]{SilvermanAEC2009}. For curves with complex multiplication (CM), the infinitude follows from Deuring's reduction theorem: at primes of good reduction, supersingularity is equivalent to the residue characteristic being inert or ramified in the CM field \cite[Ch.~13, Thm.~12]{Lang1987}. For non-CM elliptic curves the conjecture remains open in general.

Elkies proved the conjecture for elliptic curves over $\QQ$ \cite[main theorem, p.~561]{Elkies1987The} and subsequently for elliptic curves over any number field admitting a real embedding \cite[\S0, Theorem, p.~165]{CM_1989__72_2_165_0}. His argument uses the archimedean signs and local factorization properties of auxiliary Hilbert class polynomials to force new primes of supersingular reduction. Over totally imaginary fields, the real-sign argument is not directly available for an arbitrary elliptic curve (see \cite[\S0, Remark, pp.~165--166]{CM_1989__72_2_165_0}). Additional isogeny structure can still, however, restore a rational parameter to which an analogous argument may be applied.

A $\QQ$-curve is an elliptic curve over $\overline\QQ$
which is isogenous over $\overline\QQ$ to each of its
Galois conjugates. Let $K/\QQ$ be quadratic, with
nontrivial automorphism $\sigma$. A non-CM $\QQ$-curve
$E/K$ is said to have degree $p$, for $p$ prime, if
there exists a cyclic isogeny of degree $p$ between
$E$ and $E^\sigma$ over $\overline\QQ$. Such a curve
determines a rational point on the Fricke quotient
\[
X_0^+(p)=X_0(p)/\langle w_p\rangle,
\]
where $w_p$ exchanges a cyclic isogeny with its dual.
Jao \cite[Thm.~1.1]{Jao2005Supersingular} proved infinitude of
supersingular primes for elliptic curves corresponding to rational points
on $X_0^+(p)$ for $p\in\{3,5,7,11,13,19\}$, subject to the hypothesis that
the curve does not have supersingular reduction at $p$. His proof uses
class polynomials attached to distinguished Heegner points on the quotient
\cite[Props.~2.3 and 2.5, and Thms.~4.3 and 4.7]{Jao2005Supersingular}.
Level $2$, omitted from the published paper, is treated in his dissertation
\cite[\S5.2, pp.~75--80]{Jao2003Supersingular}: in the coordinate $S$
introduced below, Jao obtains infinitude if $v_q(s+128)$ is odd for some
prime $q\equiv1\pmod4$ \cite[Thm.~5.2.5]{Jao2003Supersingular}.
In this paper, we remove this restriction and establish
infinitude for every non-CM quadratic $\QQ$-curve of
degree $2$. In particular, we don't make any assumption on the reduction type at primes above $2$, hence accommodating points with supersingular reduction at the level prime.

\begin{theorem}\label{thm:prime-2-supersingular}
Let $K/\QQ$ be quadratic and let $E/K$ be a non-CM quadratic $\QQ$-curve of degree $2$. Then $E$ has infinitely many primes of good supersingular reduction.
\end{theorem}

The real quadratic case is covered by Elkies' theorem. For the imaginary quadratic case we use the Hauptmodul $G=(\eta(\tau)/\eta(2\tau))^{24}$ on $X_0(2)$ and the invariant coordinate
\[
S=G+\frac{4096}{G}
\]
on $X_0^+(2)$. We call a noncuspidal Fricke point non-CM if its underlying isogeny class has no complex multiplication. The Fricke involution acts by $G\mapsto4096/G$, and the non-CM rational points with imaginary quadratic lifts have coordinates $s\in\QQ\cap(-128,128)$ (Section~\ref{subsec:fricke-parametrization}). In fact, we prove the following modular formulation.

\begin{theorem}
\label{thm:imaginary-supersingular}
Let $s\in\QQ\cap(-128,128)$ be a non-CM rational point of
$X_0^+(2)$. Let $P\in X_0(2)(\overline\QQ)$ lie above $s$,
and suppose that $P$ is represented over a number field $F$ by
a marked pair $(E,C)$, where $C\subset E[2]$ is cyclic of order
$2$. Then $E/F$ has infinitely many primes of good
supersingular reduction.
\end{theorem}

To compare Theorem~\ref{thm:imaginary-supersingular}
with the results of Elkies and Jao, let $E/K$ be a
non-CM quadratic $\QQ$-curve of degree $2$ over an
imaginary quadratic field, with rational Fricke
coordinate $s$. Writing $j_1=j(E)$ and
$j_2=j(E^\sigma)$, the symmetric identities in
Section~\ref{subsec:fricke-parametrization} give
\[
N_{K/\QQ}(j(E)-1728)
=(j_1-1728)(j_2-1728)
=(s+128)(s-520)^2.
\]
Consequently, in the imaginary quadratic degree-$2$ setting,
Jao's level-$2$ theorem \cite[Thm.~5.2.5]{Jao2003Supersingular}
is already a consequence of Elkies' sufficient criterion
\cite[p.~566]{Elkies1987The}; see also \cite[\S5.1]{Jao2005Supersingular}.
Indeed, the two conditions are equivalent: both require a prime
$q\equiv1\pmod4$ with $v_q(s+128)$ odd.

Neither criterion applies to the family
\[
s_m=-128+\frac{1}{m^2},\qquad m\in\ZZ_{\geq2},
\]
for which $s_m+128$ is a rational square. These parameters lie in
$(-128,128)$ and are non-CM, since
\[
j_1j_2=(s_m+272)^3=\frac{(144m^2+1)^3}{m^6}\notin\ZZ,
\]
whereas singular moduli are algebraic integers. Thus
Theorem~\ref{thm:imaginary-supersingular} applies to infinitely many
rational Fricke points outside the scope of the common criterion.

For a prime $\ell\equiv1\pmod8$, put $D=-8\ell$ and $M_D=\QQ(\sqrt{-2\ell})$. Let $\OO_D$ be its maximal order and $\mathfrak p_2$ the unique prime above $2$. For an ideal class $[\mathfrak a]$ of $\OO_D$, the pair $(\CC/\mathfrak a,(\CC/\mathfrak a)[\mathfrak p_2])$ defines a distinguished CM point on $X_0(2)$. Writing $\widetilde E_{\mathfrak a}$ for this marked CM point and $A_D=\Cl(\OO_D)/\langle[\mathfrak p_2]\rangle$, we consider the integral class polynomial
\[
P_D^+(X)=\prod_{[\mathfrak a]\in A_D}(X-S(\widetilde E_{\mathfrak a})).
\]
Its construction is discussed in Section~\ref{subsec:cm-supersingular}. The main arithmetic step is described in the following theorem.

\begin{theorem}
\label{thm:auxiliary-primes}
Let $s\in\QQ\cap(-128,128)$ be non-CM, and let
$\Sigma$ be a finite set of odd rational primes. There
exist infinitely many primes $\ell\equiv1\pmod8$ outside
$\Sigma$ for which
\[
P_D^+(s)<0,\qquad (D,P_D^+(s))_2=1,
\]
and every $q\in\Sigma$ splits in $M_D$.
\end{theorem}

To see this why this theorem is important, we use Hilbert reciprocity. Negativity gives $(D,P_D^+(s))_\infty=-1$, while the dyadic norm condition and the prescribed splitting make the symbols at $2$ and the primes of $\Sigma$ trivial. At the auxiliary ramified prime $\ell$, we establish a square factorization of $P_D^+$ modulo $\ell$. Either there is already a CM intersection at $\ell$, or its local symbol is also trivial. In the latter case reciprocity forces an odd prime outside the prescribed set at which $P_D^+(s)$ has positive odd valuation and which is inert in $M_D$, after the denominators and bad-reduction primes have been included in $\Sigma$. Deuring's theorem then gives supersingular reduction at that prime.

The principal new difficulty is the dyadic norm condition. We use the ramified CM deformation theory of Herrero--Menares--Rivera-Letelier \cite[\S\S2.5--2.7 and 4--5]{herrero2021padicdistributioncmpoints}, together with explicit quaternionic symmetries, to identify the two $\QQ_2$-rational roots of $P_D^+$. The remaining roots occur in pairs whose contributions to $P_D^+(s)$ are norms from $\QQ_2(\sqrt{-2})$. Suitable splitting conditions in ring class fields force both rational roots into an arbitrarily small $2$-adic neighborhood of the CM Fricke value $128$. Their combined contribution is consequently a square in $\QQ_2^\times$. Hecke-character equidistribution permits these splitting conditions to be imposed simultaneously with the archimedean sign and the prescribed odd-prime splitting.

Section~\ref{sec:preliminaries} establishes the modular parametrization and recalls the arithmetic conventions. Section~\ref{subsec:cm-supersingular} constructs the Fricke class polynomials and describes their Galois action. Section~\ref{sec:archimedean-auxiliary} discusses the real roots and the auxiliary ramified prime. Section~\ref{subsec:dyadic} establishes the dyadic norm condition. In Section~\ref{subsec:auxiliary-prime-selection} we prove Theorem~\ref{thm:auxiliary-primes}, and in Section~\ref{subsec:reciprocity} we prove the infinitude theorems.

\section*{Acknowledgments}

The author is grateful to Dr. Sarah Arpin for her guidance and numerous advice as well as guidance throughout.
This work forms part of the author's doctoral dissertation
at Virginia Polytechnic Institute and State University.

\section*{AI Statement}
All aspects of the research and preparation of this manuscript were carried out entirely by the author, without the use of AI at any stage.

\section{Modular and arithmetic preliminaries}
\label{sec:preliminaries}

\subsection{Quadratic $\QQ$-curves and the Fricke quotient}
\label{subsec:fricke-parametrization}

We use the coarse modular curve $X_0(2)$ over $\QQ$. Its noncuspidal geometric points are isomorphism classes of pairs $(E,C)$ with $C\subset E[2]$ cyclic of order $2$. Over $\CC$ such a pair is represented by $(\CC/(\ZZ+\tau\ZZ),\langle1/2\rangle)$, with $\tau\in\mathfrak H$ determined up to $\Gamma_0(2)$. Put
\[
G(\tau)=\left(\frac{\eta(\tau)}{\eta(2\tau)}\right)^{24}.
\]
\begin{proposition}\label{prop:hauptmodul-X02}
The function $G$ is a rational Hauptmodul for $X_0(2)$, with a simple pole at $\infty$ and a simple zero at $0$.
\end{proposition}
\begin{proof}
The modularity follows from the weight-$12$ transformation law for $\Delta=\eta^{24}$ applied to $G=\Delta(\tau)/\Delta(2\tau)$. At $\infty$, with $q=e^{2\pi i\tau}$, one has
\[
G=q^{-1}\prod_{m\ge1}(1+q^m)^{-24}=q^{-1}-24+O(q).
\]
The transformation law $\eta(-1/\tau)=\sqrt{-i\tau}\,\eta(\tau)$ gives $G(-1/(2\tau))=4096/G(\tau)$, so $G$ has a simple zero at the other cusp $0$. Since it has no zeros or poles on $\mathfrak H$, it defines a degree-one map to $\PP^1$. Its rational $q$-expansion at the rational cusp gives the rational Hauptmodul; see \cite[\S\S2--3]{maier2008rationallyparametrizedmodularequations}.
\end{proof}

The Fricke involution is $w_2(E,C)=(E/C,E[2]/C)$, where the second subgroup is the kernel of the dual isogeny. Analytically it is induced by $\tau\mapsto-1/(2\tau)$. Set $S=G+4096/G$.
\begin{lemma}\label{lem:fricke-invariance}
The function $S$ is $w_2$-invariant and $\QQ(X_0^+(2))=\QQ(S)$. In particular $S$ induces an isomorphism $X_0^+(2)\simeq\PP^1_{\QQ}$.
\end{lemma}
\begin{proof}
The transformation formula above gives invariance. Since $G^2-SG+4096=0$ and $G$ is not invariant, $[\QQ(G):\QQ(S)]=2$. Thus $\QQ(S)$ is the fixed field of the involution.
\end{proof}

We use the explicit degree-$2$ parametrization of
\cite[\S5]{FernandezLarioRio2002}. In terms of the Hauptmodul $G$
introduced above, they use the Fricke-invariant parameter
\[
t=\left(\dfrac{G-64}{G+64}\right)^2
\]
on $X_0^+(2)=X_0(2)/\langle w_2\rangle$.
For $t\in\QQ^\times$ nonsquare, its square class determines
the quadratic field $\QQ(\sqrt{t})$, and the corresponding
$j$-invariant is
\[
j_t=64\dfrac{(5+3\sqrt{t})^3}
{(\sqrt{t}-1)^2(\sqrt{t}+1)}.
\]
A corresponding elliptic curve is
\[
C_t:\quad
y^2=x^3-6(5+3\sqrt{t})x+8(7+9\sqrt{t}).
\]
Moreover, every non-CM quadratic $\QQ$-curve of degree $2$
arises, up to Galois conjugation and quadratic twisting
over $\QQ(\sqrt{t})$, from such a parameter $t$ \cite[\S5, paragraph preceding Prop.~5.1]{FernandezLarioRio2002}.

The two invariant parameters satisfy
\[
t=\frac{S-128}{S+128},\qquad S=128\frac{1+t}{1-t}.
\]
We write $s$ for the value of $S$ at a rational Fricke point. Thus the
imaginary quadratic members of the degree-$2$ family correspond to
non-CM parameters $s\in\QQ\cap(-128,128)$, equivalently $t<0$.
For later use, let $j_1=j(E)$ and $j_2=j(E/C)$ denote the
two $j$-invariants associated with a point $(E,C)$ of $X_0(2)$.
The level-$2$ modular equations
\cite[\S3.2, Table~7, $N=2$]
{maier2008rationallyparametrizedmodularequations}
give
\[
j_1=\frac{(G+256)^3}{G^2},
\qquad
j_2=\frac{(G+16)^3}{G}.
\]
Here Maier's Hauptmodul $t_2$ is related to our coordinate
by $t_2=4096/G$. Consequently,
\[
j_1+j_2=S^2+49S-6656,
\qquad
j_1j_2=(S+272)^3.
\]
Eliminating the higher powers of $S$ gives, whenever $j_1+j_2+191025\ne0$,
\[
S=
\frac{
j_1j_2-767(j_1+j_2)-25228800
}{
j_1+j_2+191025
}.
\]

The maximal order of discriminant $-8$ has class number one
\cite[Thm.~12.34]{Cox2013}. Its distinguished level-$2$ point is
represented by $\tau_0=i/\sqrt2$: multiplication by $\sqrt{-2}$ on
$\ZZ+\tau_0\ZZ$ preserves the lattice and has kernel generated by $1/2$.
Indeed, $\sqrt{-2}=2\tau_0$ and $\sqrt{-2}\tau_0=-1$. The quotient lattice,
up to homothety, is $\ZZ+\sqrt{-2}\ZZ$. Since $w_2(\tau_0)=\tau_0$ and
$G(\tau_0)>0$ by the product expansion, $G(\tau_0)=64$.
The two Fricke fixed values, obtained from $G=4096/G$, are therefore
\[
\begin{array}{c|c|c}
G&S&j_1=j_2\\ \hline
64&128&8000\\
-64&-128&1728
\end{array}
\]
by the modular formulas above
\cite[\S1.2, (1.6), and \S3.1, (3.2)]{maier2008rationallyparametrizedmodularequations};
see also \cite[\S10C, calculation following (10.22)]{Cox2013} for the
singular modulus $8000$. The value $S=128$ is the reference CM value
for the dyadic argument.

\begin{definition}
\label{def:qcurve-fricke-data}
Let $K/\QQ$ be quadratic, let $\sigma$ be its nontrivial
automorphism, and let $E/K$ be non-CM with a cyclic
$2$-isogeny $\phi:E\to E^\sigma$ over $\overline\QQ$.
Put
\[
C_\phi=\ker\phi,\qquad
P_\phi=(E,C_\phi),\qquad
s_\phi=S(P_\phi),\qquad
t_\phi=\left(\frac{G(P_\phi)-64}{G(P_\phi)+64}\right)^2.
\]
The last expression is defined because $G(P_\phi)=-64$
would imply $j(E)=1728$, contrary to the non-CM hypothesis.
\end{definition}

\begin{lemma}
\label{lem:qcurve-fricke-descent}
With the notation of Definition~\ref{def:qcurve-fricke-data},
the subgroup $C_\phi$ is defined over $K$, and
$P_\phi\in X_0(2)(K)$ satisfies
\[
P_\phi^\sigma=w_2(P_\phi).
\]
Moreover, $s_\phi$ is rational and non-CM,
\[
t_\phi=\frac{s_\phi-128}{s_\phi+128}
\in\QQ^\times\setminus\QQ^{\times2},
\qquad K=\QQ(\sqrt{t_\phi}).
\]
It follows that $K$ is imaginary quadratic if and only if
$-128<s_\phi<128$.
\end{lemma}

\begin{proof}
Because $E$ is non-CM,
$\End_{\overline\QQ}(E)=\ZZ$, and
$\Hom_{\overline\QQ}(E,E^\sigma)$ is a free
$\ZZ$-module of rank $1$. Its elements of degree $2$ are
therefore precisely $\phi$ and $-\phi$: if $\psi$ is a
generator, then $\deg(m\psi)=m^2\deg(\psi)$, and the existence
of $\phi$ of degree $2$ forces $\deg(\psi)=2$ and
$m=\pm1$. For every $\tau\in\Gal(\overline\QQ/K)$, the
conjugate $\phi^\tau:E\to E^\sigma$ is also a degree-$2$
isogeny. Thus $\ker(\phi^\tau)=\ker\phi=C_\phi$, proving that
$C_\phi$ is defined over $K$.

The conjugate isogeny $\phi^\sigma:E^\sigma\to E$ and the
dual isogeny $\widehat\phi:E^\sigma\to E$ are both of degree
$2$. The same rank-$1$ argument shows that they have the
same kernel. By the moduli description of the Fricke involution
in \S\ref{subsec:fricke-parametrization}, this gives
$P_\phi^\sigma=w_2(P_\phi)$. Lemma~\ref{lem:fricke-invariance}
therefore implies
\[
s_\phi^\sigma=S(P_\phi^\sigma)=S(w_2(P_\phi))=S(P_\phi)=s_\phi,
\]
so $s_\phi\in\QQ$. Since its underlying curve is $E$,
which is non-CM, the Fricke point $s_\phi$ is non-CM as well.

If $j(E)$ were rational, the curves $E$ and $E^\sigma$
would be isomorphic over $\overline\QQ$. Composing such an
isomorphism with $\phi$ would yield a degree-$2$ self-isogeny
of the non-CM curve $E$, impossible because every nonzero
endomorphism of $E$ is multiplication by an integer and hence
has square degree. Thus $\QQ(j(E))=K$.

The Hauptmodul $G(P_\phi)$ belongs to $K$ and satisfies
\[
j(E)=\frac{(G(P_\phi)+256)^3}{G(P_\phi)^2}
\]
by \S\ref{subsec:fricke-parametrization}. Therefore
$\QQ(G(P_\phi))=K$. The identity
\[
t_\phi=\left(\frac{G(P_\phi)-64}{G(P_\phi)+64}\right)^2
 =\frac{s_\phi-128}{s_\phi+128}
\]
was established in the same subsection. The Fricke fixed-point
values $s_\phi=\pm128$ correspond to CM curves and cannot arise
here. Since $\QQ(G(P_\phi))=K$ is quadratic, the quantity
$(G(P_\phi)-64)/(G(P_\phi)+64)$ is not rational, and consequently
$K=\QQ(\sqrt{t_\phi})$ with $t_\phi$ nonsquare. Finally,
$t_\phi<0$ if and only if $-128<s_\phi<128$, as claimed.
\end{proof}
The relation between quadratic $\QQ$-curves and rational Fricke points is classical \cite[\S5]{Quer2001}\cite[\S5]{FernandezLarioRio2002}; the preceding lemma makes the field of the lift explicit. The remaining case of Theorem~\ref{thm:prime-2-supersingular} is thus $s\in\QQ\cap(-128,128)$.

\subsection{Complex multiplication and class-field reciprocity}
\label{subsec:cm-theory}
\label{subsubsec:cm-ideal-isogenies-background}
\label{subsubsec:cm-hilbert-class-field-background}
\label{subsubsec:cm-class-polynomial-background}
\label{subsubsec:cm-ring-class-background}

For a negative fundamental discriminant $D$ write $M_D=\QQ(\sqrt D)$, $\OO_D=\OO_{M_D}$, and $H_D$ for the Hilbert class field of $M_D$. The isomorphism classes of complex elliptic curves with CM by $\OO_D$ are parametrized by $\Cl(\OO_D)$ via $E_{\mathfrak a}=\CC/\mathfrak a$ \cite[Ch.~II, Prop.~1.2]{Silverman1994AdvancedTI}\cite[Thm.~10.14 and Cor.~10.20]{Cox2013}.

For an integral ideal $\mathfrak b\subseteq\OO_D$, the ideal isogeny has kernel
\[
E_{\mathfrak a}[\mathfrak b]=\mathfrak b^{-1}\mathfrak a/\mathfrak a,
\qquad E_{\mathfrak a}/E_{\mathfrak a}[\mathfrak b]\simeq E_{\mathfrak b^{-1}\mathfrak a},
\]
and degree $N_{M_D/\QQ}(\mathfrak b)$ \cite[Ch.~II, Prop.~1.4]{Silverman1994AdvancedTI}. The Artin map induces an isomorphism
\[
\operatorname{Art}_D:\Cl(\OO_D)\xrightarrow{\sim}\Gal(H_D/M_D).
\]
We use arithmetic Frobenius, so that for $\sigma_{\mathfrak b}=\operatorname{Art}_D([\mathfrak b])$ the main theorem of CM gives
\[
E_{\mathfrak a}^{\sigma_{\mathfrak b}}\simeq E_{\mathfrak a\mathfrak b^{-1}},\qquad j(E_{\mathfrak a})^{\sigma_{\mathfrak b}}=j(E_{\mathfrak a\mathfrak b^{-1}}).
\]
The singular moduli are algebraic integers and $M_D(j(E_{\mathfrak a}))=H_D$ \cite[Thm.~11.36 and Corollaries~11.34 and 11.37]{Cox2013}\cite[Ch.~II, Thms.~4.3, 6.1 and 8.2]{Silverman1994AdvancedTI}. For an unramified prime ideal its Artin symbol is the Frobenius, of order equal to its residue degree \cite[Thm.~5.23, Lem.~5.19 and Cor.~5.21]{Cox2013}.

The extension $H_D/\QQ$ is generalized dihedral: complex conjugation $c$ acts on ideal classes by inversion, since $\mathfrak a\overline{\mathfrak a}$ is principal, and hence $c\sigma c^{-1}=\sigma^{-1}$ for $\sigma\in\Gal(H_D/M_D)$ \cite[Lems.~7.14(iii) and 9.3]{Cox2013}.

For an imaginary quadratic field $K$ and an order $\OO_f=\ZZ+f\OO_K$, the ring class field $H_f$ satisfies $\Gal(H_f/K)\simeq\Pic(\OO_f)$. A rational prime coprime to $f\disc(K)$ splits completely in $H_f/\QQ$ if and only if it is represented by the principal form of discriminant $f^2\disc(K)$. The field $H_f$ is Galois over $\QQ$ and ramifies only at primes dividing $f\disc(K)$ \cite[Prop.~7.22, Thm.~8.6, Lem.~9.3 and \S9A]{Cox2013}.

\subsection{Genus theory and CM reduction}
\label{subsubsec:quadratic-forms-background}
\label{subsubsec:cm-genus-background}

A primitive positive definite form $Q=[a,b,c]$ of discriminant $D=b^2-4ac$ corresponds to the ideal class of $a\ZZ+\frac{-b+\sqrt D}{2}\ZZ$, with CM parameter
\[
\tau_Q=\frac{-b+\sqrt D}{2a}.
\]
Proper equivalence of forms corresponds to homothety of ideals \cite[Thm.~7.7 and Cor.~10.20]{Cox2013}.

For a factorization $D=\prod_{j=1}^g d_j^*$ into signed prime discriminants, the odd factors have the form $$p^*=(-1)^{(p-1)/2}p,$$ and the possible discriminantal $2$-parts are $1,-4,8,-8$. The genus character attached to $d_j^*$ is $$\chi_{d_j^*}([Q])=\left(\frac{d_j^*}{m}\right),$$ where $m$ is any integer represented by $Q$ and prime to $D$, and the symbol is the Kronecker symbol. The genus characters have the single relation $\prod_j\chi_{d_j^*}=1$ and their common kernel is $2\Cl(\OO_D)$ \cite[Prop.~3.11 and Thm.~3.15]{Cox2013}\cite[\S2, Thm.~2.1]{Stevenhagen2022Redei}.

\begin{theorem}[Gauss genus theory]\label{thm:gauss-genus-theory}
    If $D<0$ is fundamental and $D=\prod_{j=1}^g d_j^\ast$ is its prime-discriminant factorization, then \[
    \dim_{\FF_2}(\Cl(\OO_D)/2\Cl(\OO_D))=g-1.
    \]
    Equivalently, \[
    \lvert \Cl(\OO_D)[2]\rvert =2^{g-1}.
    \]
\end{theorem}

For an imaginary quadratic field the ordinary and narrow class groups coincide; the equality of the two cardinalities in the theorem follows also from multiplication by $2$ on the finite class group. See \cite[Thm.~2.1]{Stevenhagen2022Redei} and \cite[Thms.~3.15 and 6.1]{Cox2013}.

By Deuring's reduction theorem a CM elliptic curve with good reduction in residue characteristic $q$ reduces to an ordinary curve if $q$ splits in the CM field, and to a supersingular curve if $q$ is inert or ramified. One may pass to a finite extension to obtain good reduction for a CM curve \cite[Ch.~13, \S4, Thm.~12]{Lang1987}\cite[Ch.~II, Thm.~6.4]{Silverman1994AdvancedTI}. Supersingularity is invariant under isogeny and extension of the residue field. The geometric endomorphism algebra of a supersingular elliptic curve is the quaternion algebra ramified exactly at $q$ and $\infty$ \cite[Thm.~42.1.9]{Voight2021}.

\subsection{Quadratic Hilbert symbols}
\label{subsubsec:cm-hilbert-symbol-background}

For each place $v$ of $\QQ$ write $(a,b)_v$ for the quadratic Hilbert symbol on $\QQ_v^\times$. It is symmetric, bimultiplicative, and depends only on square classes. For nonsquare $d$, $(d,x)_v=1$ if and only if $x$ is a norm from $\QQ_v(\sqrt d)$; if $d$ is a square, the symbol is identically $1$ \cite[Ch.~III, \S1.1, Props.~1--2]{SerreCourseArithmetic}. For odd $q$, if $a=q^\alpha u$ and $b=q^\beta v$ with $u,v\in\ZZ_q^\times$, then
\[
(a,b)_q=(-1)^{\alpha\beta(q-1)/2}\left(\frac{u}{q}\right)^\beta\left(\frac{v}{q}\right)^\alpha
\]
\cite[Ch.~III, \S1.2, Thm.~1]{SerreCourseArithmetic}. In particular:

\begin{corollary}\label{cor:unramified-quadratic-norms}
    Suppose that $d\in\ZZ_q^\times$ is a nonsquare modulo $q$. Then $\QQ_q(\sqrt{d})/\QQ_q$ is the unramified quadratic extension. For $x=q^mu$ with $u \in \ZZ_q^\times$, the formula above gives \[
    (d,x)_q=\left( \dfrac{d}{q} \right)^m=(-1)^m.
    \]
    Consequently, \[
    x \in N_{\QQ_q(\sqrt{d})/\QQ_q}(\QQ_q(\sqrt{d})^\times) \iff v_q(x) \equiv 0 \pmod 2.
    \]
\end{corollary}

\begin{corollary}
\label{cor:ramified-quadratic-norms}
Let $q$ be an odd prime and suppose that
$d\in\QQ_q^\times$ satisfies $v_q(d)$ odd.
Then $\QQ_q(\sqrt d)/\QQ_q$ is a ramified
quadratic extension. For every
$u\in\ZZ_q^\times$, the explicit
Hilbert-symbol formula gives
\[
(d,u)_q=\left(\frac{\overline u}{q}\right).
\]
Consequently, by the local norm criterion,
\[
u\in
N_{\QQ_q(\sqrt d)/\QQ_q}
\bigl(\QQ_q(\sqrt d)^\times\bigr)
\iff
\overline u\in\FF_q^{\times2}.
\]
\end{corollary}

At the real place $(a,b)_\infty=-1$ exactly when $a,b<0$. At $2$ we use $\ZZ_2^{\times2}=1+8\ZZ_2$ \cite[Ch.~II, \S3.3, Thm.~4]{SerreCourseArithmetic}. Hilbert reciprocity asserts that for $a,b\in\QQ^\times$ all but finitely many symbols are $1$ and
\[
\prod_{v\le\infty}(a,b)_v=1
\]
\cite[Ch.~III, \S2.1, Thm.~3]{SerreCourseArithmetic}.

\section{Fricke class polynomials of discriminant $D=-8\ell$}
\label{subsec:cm-supersingular}

\subsection{Distinguished CM points and Fricke orbits}

Let $\ell\equiv1\pmod8$ be prime and put
\[
D=-8\ell,\qquad M_D=\QQ(\sqrt{-2\ell}),\qquad
\OO_D=\ZZ[\sqrt{-2\ell}],\qquad h(D)=\#\Cl(\OO_D).
\]
The discriminant $D$ is fundamental. The unique prime above $2$ is
$\mathfrak p_2=(2,\sqrt{-2\ell})$, with $\mathfrak p_2^2=(2)$ and
$N(\mathfrak p_2)=2$. Its class has order exactly $2$, since the norm
equation $x^2+2\ell y^2=2$ has no integral solution. Put
\[
A_D=\Cl(\OO_D)/\langle[\mathfrak p_2]\rangle.
\]
For a fractional $\OO_D$-ideal $\mathfrak a$, define the distinguished
marked CM point
\[
\widetilde E_{\mathfrak a}=(E_{\mathfrak a},E_{\mathfrak a}[\mathfrak p_2])
\in X_0(2)(\CC),\qquad E_{\mathfrak a}=\CC/\mathfrak a.
\]
Here $E_{\mathfrak a}[\mathfrak p_2]=\mathfrak p_2^{-1}\mathfrak a/\mathfrak a$
is cyclic of order $2$ by the ideal-isogeny correspondence of
\S\ref{subsubsec:cm-ideal-isogenies-background}. We write
$S(\widetilde E_{\mathfrak a})$ for the coordinate of its Fricke image.
This is the level-$2$ marked CM construction used for discriminants
$-4\ell$ in \cite[Lem.~5.2.1 and Prop.~5.2.2]{Jao2003Supersingular}.

\begin{proposition}
\label{prop:cm-fricke-orbits}
Let $D=-8\ell$, with $\ell\equiv1\pmod8$ prime,
and retain the notation above.

The assignment
\[
\Cl(\OO_D)\to X_0(2)(\CC),
\qquad
[\mathfrak a]\mapsto\widetilde E_{\mathfrak a},
\]
is well-defined and injective. Moreover, the Fricke
involution acts on these points by
\[
w_2(\widetilde E_{\mathfrak a})
=
\widetilde E_{\mathfrak a\mathfrak p_2}.
\]
Consequently,
\[
S(\widetilde E_{\mathfrak a})
=
S(\widetilde E_{\mathfrak b})
\]
if and only if
\[
[\mathfrak b]=[\mathfrak a]
\quad\text{or}\quad
[\mathfrak b]=[\mathfrak a\mathfrak p_2].
\]
Thus the CM points arising from the distinguished
$\mathfrak p_2$-isogenies are naturally indexed
on $X_0^+(2)$ by
\[
A_D=
\Cl(\OO_D)/\langle[\mathfrak p_2]\rangle.
\]
There are exactly $h(D)/2$ distinct
such points.
\end{proposition}

\begin{proof}
The construction respects homothety of ideals and is injective by the
classification of the underlying CM elliptic curves
(\S\ref{subsec:cm-theory}). The quotient by $E_{\mathfrak a}[\mathfrak p_2]$
is $E_{\mathfrak p_2^{-1}\mathfrak a}$, and the kernel of the dual isogeny is
\[
\frac{\frac12\mathfrak a}{\mathfrak p_2^{-1}\mathfrak a}
=\frac{\mathfrak p_2^{-2}\mathfrak a}{\mathfrak p_2^{-1}\mathfrak a}
=E_{\mathfrak p_2^{-1}\mathfrak a}[\mathfrak p_2],
\]
using $\mathfrak p_2^2=(2)$. Hence
$w_2(\widetilde E_{\mathfrak a})=\widetilde E_{\mathfrak p_2^{-1}\mathfrak a}
=\widetilde E_{\mathfrak a\mathfrak p_2}$, since
$\mathfrak p_2^{-1}=\frac12\mathfrak p_2$. By
Lemma~\ref{lem:fricke-invariance}, equality of $S$-coordinates is precisely
membership in the same Fricke orbit. The asserted indexing by $A_D$ and
the count $h(D)/2$ follow.
\end{proof}

\subsection{Galois action and integrality}

We use the Artin-map convention of
\S\ref{subsubsec:cm-hilbert-class-field-background} and write
$\sigma_{\mathfrak b}=\operatorname{Art}_D([\mathfrak b])$.

\begin{lemma}[CM reciprocity for distinguished level-$2$ points]
\label{lem:cm-reciprocity-level2}
Let $D=-8\ell$, with $\ell\equiv1\pmod8$ prime,
and retain the notation above. For every
$[\mathfrak a],[\mathfrak b]\in\Cl(\OO_D)$,
the distinguished CM point $\widetilde E_{\mathfrak a}$
is defined over $H_D$, and
\[
\widetilde E_{\mathfrak a}^{\sigma_{\mathfrak b}}
=
\widetilde E_{\mathfrak a\mathfrak b^{-1}}
\]
as points of $X_0(2)$.

Consequently,
\[
S(\widetilde E_{\mathfrak a})^{\sigma_{\mathfrak b}}
=
S(\widetilde E_{\mathfrak a\mathfrak b^{-1}}).
\]

Moreover, the induced action of $\Gal(H_D/M_D)$
on the distinct values $S(\widetilde E_{\mathfrak a})$
factors through $A_D$ and is simply transitive.
It follows that,
\[
M_D\bigl(S(\widetilde E_{\mathfrak a})\bigr)
=
H_D^{\langle\sigma_{\mathfrak p_2}\rangle}.
\]
\end{lemma}

\begin{proof}
Since $H_D=M_D(j(E_{\mathfrak a}))$, the curve admits a model over $H_D$
\cite[Ch.~II, Thm.~4.1]{Silverman1994AdvancedTI}
\cite[Ch.~III, Prop.~1.4(b)--(c)]{SilvermanAEC2009}.
As $M_D\subset H_D$, its CM endomorphisms are defined over $H_D$
\cite[Ch.~II, Thm.~2.2(b)]{Silverman1994AdvancedTI}; consequently the
common kernel $E_{\mathfrak a}[\mathfrak p_2]$ is an $H_D$-rational
subgroup scheme.

Choose $\mathfrak b$ integral and coprime to $\mathfrak p_2$.
The ideal isogeny $E_{\mathfrak a}\to E_{\mathfrak a\mathfrak b^{-1}}$
is $\OO_D$-linear and of odd degree, so it induces an isomorphism on
$\mathfrak p_2$-torsion. The CM reciprocity law with its compatible
$\OO_D$-actions (\S\ref{subsubsec:cm-hilbert-class-field-background})
therefore gives
\[
\widetilde E_{\mathfrak a}^{\sigma_{\mathfrak b}}
=\widetilde E_{\mathfrak a\mathfrak b^{-1}},\qquad
S(\widetilde E_{\mathfrak a})^{\sigma_{\mathfrak b}}
=S(\widetilde E_{\mathfrak a\mathfrak b^{-1}}).
\]
By Proposition~\ref{prop:cm-fricke-orbits}, the stabilizer of each
$S$-value is precisely $\langle\sigma_{\mathfrak p_2}\rangle$.
Thus the quotient $A_D$ acts simply transitively on these values,
and the field identity follows by Galois correspondence.
\end{proof}

\begin{definition}\label{def:class-polynomial}
We define
\[
P_D^+(X)
=
\prod_{[\mathfrak a]\in A_D}
\left(X-S(\widetilde E_{\mathfrak a})\right),
\]
where the product runs over the classes
$[\mathfrak a]\in A_D$, with a fractional ideal
$\mathfrak a$ chosen to represent each class.
By Proposition~\ref{prop:cm-fricke-orbits}, the value
$S(\widetilde E_{\mathfrak a})$ depends only on the
class of $\mathfrak a$ in $A_D$, so the polynomial
is independent of the choices of representatives.
\end{definition}

By Lemma~\ref{lem:cm-reciprocity-level2}, $P_D^+$ is the minimal polynomial
of any of its roots over $M_D$. Writing
$L_D=H_D^{\langle\sigma_{\mathfrak p_2}\rangle}$, we have
\[
P_D^+(s)=N_{L_D/M_D}(s-S(\widetilde E_{\mathfrak a}))
\qquad(s\in M_D).
\]

\begin{proposition}\label{prop:class-poly-integral}
The polynomial $P_D^+(X)$ belongs to $\ZZ[X]$
and is monic and separable of degree $h(D)/2$.
Its roots are precisely the distinct $S$-coordinates
of the CM points arising from the distinguished
$\mathfrak p_2$-isogenies on $X_0^+(2)$.
\end{proposition}

\begin{proof}
Monicity, separability and the degree follow from
Proposition~\ref{prop:cm-fricke-orbits}.
Lemma~\ref{lem:cm-reciprocity-level2} shows that $\Gal(H_D/M_D)$
permutes the roots. Since $\overline{\mathfrak p_2}=\mathfrak p_2$,
complex conjugation acts by
\[
\overline{S(\widetilde E_{\mathfrak a})}
=S(\widetilde E_{\overline{\mathfrak a}}),\qquad
[\overline{\mathfrak a}]=[\mathfrak a]^{-1}.
\]
Hence the root set is $\Gal(H_D/\QQ)$-stable and $P_D^+\in\QQ[X]$.

For any root $\alpha=S(\widetilde E_{\mathfrak a})$, the two associated
$j$-invariants are singular moduli and satisfy $(\alpha+272)^3=j_1j_2$
(\S\ref{subsec:fricke-parametrization}). Since $j_1j_2$ is an algebraic
integer, $\alpha$ is integral by transitivity of integrality. The
coefficients of $P_D^+$ are therefore rational algebraic integers.
\end{proof}

\subsection{A numerical example}

\begin{example}\label{ex:adapted-class-polynomial}
Take $\ell=17$, so $D=-136$, and put $\omega=\sqrt{-34}$.
The reduced forms are $[1,0,34], [2,0,17], [5,2,7], [5,-2,7]$;
the two $\mathfrak p_2$-orbits are represented by $[2,0,17]$ and $[5,2,7]$.
For the first form the CM parameter is $\tau_1=\omega/2$, with distinguished
subgroup generated by $1/2$. For the second, $u=(-1+\omega)/5$ and the
subgroup is generated by $(1+u)/2$, since $\omega(1+u)/2=2u-3$.
The change of basis $(1+u,-1)$ gives the standard marked parameter
$\tau_2=-1/(1+u)=(-4+\omega)/10$. Thus
\[
P_{-136}^+(X)=(X-S(\tau_1))(X-S(\tau_2)).
\]
The $q$-expansion in Proposition~\ref{prop:hauptmodul-X02} gives
$S(\tau_1)\approx90284411.2374825232$ and
$S(\tau_2)\approx-123.2374825232$. Using the integrality of the
coefficients and sufficiently precise $q$-expansions gives
\[
P_{-136}^+(X)=X^2-90284288X-11126423552.
\]
For the curve $C_t$ of \S\ref{subsec:fricke-parametrization} with $t=-5$,
we have $s=-256/3$ and
\[
P_{-136}^+(-256/3)=-\frac{30799413248}{9}
=-\frac{2^{14}\cdot1879847}{9}<0.
\]
\end{example}

\subsection{Genus theory and the number of real roots}

\begin{lemma}\label{lem:class-group-two-torsion}
Let $D=-8\ell$, where $\ell\equiv1\pmod8$ is
prime. Then
\[
\Cl(\OO_D)[2]
=
\{1,[\mathfrak p_2]\}.
\]
Moreover, the quotient $A_D$ has exactly two elements of order dividing $2$.
In other words,
\[
\#A_D[2]=2,
\]
where
\[
A_D[2]
\coloneqq
\{\alpha\in A_D:\alpha^2=1\}.
\]
Consequently, the class polynomial $P_D^+$
has exactly two real roots.
\end{lemma}

\begin{proof}
Since $D=(-8)\ell$ has two prime-discriminant factors, genus theory
(Theorem~\ref{thm:gauss-genus-theory}) gives $\#\Cl(\OO_D)[2]=2$.
As $[\mathfrak p_2]$ has order $2$, it generates this subgroup; the
$2$-primary part of $\Cl(\OO_D)$ is consequently cyclic of order $2^m$
for some $m\ge1$.

The form $[2,0,\ell]$ representing $[\mathfrak p_2]$ represents
$\ell+2$, coprime to $D$. Its genus character at $\ell$ is
\[
\chi_\ell([\mathfrak p_2])
=\left(\frac{\ell}{\ell+2}\right)
=\left(\frac{2}{\ell}\right)=1,
\]
by quadratic reciprocity and $\ell\equiv1\pmod8$. Since
$\chi_{-8}\chi_\ell=1$, the principal genus theorem
(\S\ref{subsubsec:cm-genus-background}) implies
$[\mathfrak p_2]\in2\Cl(\OO_D)$. This forces $m\ge2$; the $2$-primary
part of $A_D$ is therefore cyclic of order $2^{m-1}$, and $\#A_D[2]=2$.

By the proof of Proposition~\ref{prop:class-poly-integral}, complex
conjugation acts on the root labels $A_D$ by inversion. The real roots
are precisely those labeled by $A_D[2]$.
\end{proof}
\section{Archimedean and auxiliary-prime conditions}
\label{sec:archimedean-auxiliary}

\subsection{Location of the real roots}
\label{subsec:two-real-roots}

By Lemma~\ref{lem:class-group-two-torsion}, the polynomial
$P_D^+$ has exactly two real roots. We construct them separately,
following the general approach of Jao's analysis of real CM roots
on Fricke quotients \cite[\S3, pp.~212--214]{Jao2005Supersingular}.

\subsubsection{The unbounded real root}\label{subsubsec:unbounded-real-root}

\begin{proposition}\label{prop:unbounded-real-root}
Let $D=-8\ell$, where $\ell\equiv1\pmod8$ is prime, and set
\[
\tau_\infty=i\sqrt{\frac{\ell}{2}}.
\]
Then
\[
\rho_\infty(D)\coloneqq S(\tau_\infty)
\]
is a root of $P_D^+$ satisfying
\[
\rho_\infty(D)>128.
\]
Moreover,
\[
\rho_\infty(D)\sim e^{2\pi\sqrt{\ell/2}}
\qquad\text{as }\ell\to\infty,
\]
and in fact $\rho_\infty(D)\to+\infty$.
\end{proposition}

\begin{proof}
The form $[2,0,\ell]$ has discriminant $D$ and parameter
$\tau_\infty=\sqrt{-2\ell}/2$. Its distinguished subgroup is generated
by $1/2$, since $\sqrt{-2\ell}/2=\tau_\infty$ belongs to the lattice.
Thus $S(\tau_\infty)$ is a root of $P_D^+$.
For $q=e^{-2\pi y}$ the product expansion gives $G(iy)>0$ and
\[
\frac{d}{dy}\log G(iy)=2\pi+48\pi\sum_{n\ge1}\frac{nq^n}{1+q^n}>0.
\]
As $G(i/\sqrt2)=64$ and $\ell>1$, we have $G(\tau_\infty)>64$, hence
$S(\tau_\infty)-128=(G(\tau_\infty)-64)^2/G(\tau_\infty)>0$.
The expansion $G=q^{-1}-24+O(q)$ yields the stated asymptotic for $S$.
\end{proof}

\subsubsection{The bounded real root}\label{subsubsec:bounded-real-root}
The real quadratic field $F=\QQ(\sqrt2)$ has class number one \cite[Ch.~I, \S6]{NeukirchANT1999}. The unit $1+\sqrt2$ has norm $-1$, so its narrow class number is also one \cite[Ch.~I, \S7, Ex.~2]{NeukirchANT1999}\cite[\S2, (4)]{Stevenhagen2022Redei}.

\begin{lemma}\label{lem:bounded-root-normalization}
Let $\ell\equiv1\pmod8$ be prime. There exist positive
integers $A,B$ such that
\[
\ell=A^2-2B^2,
\qquad 0<\frac BA<\frac12.
\]
Moreover, $\gcd(A,B)=1$, $A$ is odd, and $B$ is even.
\end{lemma}

\begin{proof}
Since $\ell\equiv1\pmod8$, the prime $\ell$ splits in
$F=\QQ(\sqrt2)$. By the fact that $F$ has narrow class
number $1$,
a prime ideal above $\ell$ admits a totally positive
generator
\[
\alpha=A+B\sqrt2\in\ZZ[\sqrt2]
\]
with norm
\[
A^2-2B^2=\ell.
\]
Let $\alpha'=A-B\sqrt2$. Total positivity gives
$\alpha,\alpha'>0$, so $A>0$. Set
\[
R=\frac{\alpha}{\alpha'}>0,
\qquad \varepsilon=3+2\sqrt2.
\]
The element $\varepsilon$ is totally positive and has norm
$1$. Replacing $\alpha$ by $\varepsilon^n\alpha$
replaces $R$ by $\varepsilon^{2n}R$, whereas replacing
$\alpha$ by $\alpha'$ replaces $R$ by $R^{-1}$.
We may therefore choose a generator, and if necessary
conjugate it, so that
\[
1\leq R\leq\varepsilon.
\]
The inequalities are strict. Indeed, $R=1$ would give
$B=0$ and hence $\ell=A^2$, impossible for a prime;
and $R=\varepsilon$ would give $B/A=1/2$ and hence
$\ell=2B^2$, impossible for an odd prime.

Writing $x=B/A$, we have
\[
R=\frac{1+x\sqrt2}{1-x\sqrt2}.
\]
This expression is strictly increasing for
$-1/\sqrt2<x<1/\sqrt2$, with $R=1$ at $x=0$
and $R=\varepsilon$ at $x=1/2$. Thus
\[
0<\frac BA<\frac12,
\]
and $B>0$. Since any common divisor of
$A$ and $B$ has square dividing the prime $\ell$,
we have $\gcd(A,B)=1$. Finally, the norm equation
shows that $A$ is odd. Reducing it modulo $8$ gives
\[
1\equiv A^2-2B^2\equiv1-2B^2\pmod8,
\]
so $B$ is even.
\end{proof}

\begin{lemma}\label{lem:fricke-real-arc}
On the semicircle $|\tau|=1/\sqrt2$ in the upper
half-plane, $S(\tau)$ is real and satisfies
\[
-128\leq S(\tau)\leq128.
\]
The arc
\[
\mathcal A_2=\left\{\tau\in\mathfrak H:
|\tau|=\frac1{\sqrt2},\quad
-\frac12<\Re(\tau)<0\right\}
\]
has endpoints $i/\sqrt2$ and $(-1+i)/2$, at which
$S$ takes the values $128$ and $-128$, respectively.
\end{lemma}

\begin{proof}
If $|\tau|^2=1/2$, then the Fricke involution
satisfies
\[
w_2(\tau)=-\frac1{2\tau}=-\overline\tau.
\]
By Lemma~\ref{lem:fricke-invariance},
\[
G(w_2\tau)=\frac{4096}{G(\tau)}.
\]
Since the Fourier expansion of $G$ has real
coefficients, $G(-\overline\tau)=\overline{G(\tau)}$.
Consequently,
\[
|G(\tau)|^2=4096,
\qquad |G(\tau)|=64,
\]
and therefore
\[
S(\tau)=G(\tau)+\overline{G(\tau)}
=2\Re G(\tau)\in[-128,128].
\]
The endpoints of $\mathcal A_2$ follow from the
circle equation. The value
$S(i/\sqrt2)=128$ was computed in
\S\ref{subsec:fricke-parametrization}.
At $\tau_-=(-1+i)/2$, we have
$w_2(\tau_-)=\tau_-+1$; hence modular invariance
and the Fricke transformation give
$G(\tau_-)^2=4096$.
Moreover, $\tau_-=-1/(i+1)$ is
$\SL_2(\ZZ)$-equivalent to $i$, so $j(\tau_-)=1728$.
The level-$2$ modular formulas of
\S\ref{subsec:fricke-parametrization} give
$j=8000$ when $G=64$, ruling out that sign.
Thus $G(\tau_-)=-64$, and $S(\tau_-)=-128$.
\end{proof}
Choose $A,B$ as in Lemma~\ref{lem:bounded-root-normalization},
and define
\[
\tau_{A,B}=\frac{-4B+\sqrt D}{4A}
=-\frac BA+i\frac{\sqrt\ell}{\sqrt2 A}.
\]
\begin{proposition}\label{prop:bounded-real-root}
Let $\tau_{A,B}$ be defined as above.
\[
\rho_b(D)\coloneqq S(\tau_{A,B})
\]
is a root of $P_D^+$ and satisfies
\[
-128<\rho_b(D)<128.
\]
It is the unique real root of $P_D^+$ in that interval.
\end{proposition}

\begin{proof}
The form $[2A,4B,A]$ is primitive by Lemma~\ref{lem:bounded-root-normalization}
and has discriminant $-8(A^2-2B^2)=D$. Thus its CM parameter is
$\tau=\tau_{A,B}$. Since $\sqrt{-2\ell}/2=A\tau+B$ belongs to
$\Lambda=\ZZ+\ZZ\tau$, the distinguished subgroup of $\CC/\Lambda$
is generated by $1/2$. Hence $S(\tau)$ is a root of $P_D^+$.

The norm equation gives $|\tau|^2=(B^2+\ell/2)/A^2=1/2$, and the
normalization gives $-1/2<\Re\tau<0$. Thus $\tau\in\mathcal A_2$ and
Lemma~\ref{lem:fricke-real-arc} gives $S(\tau)\in[-128,128]$.
Equality at either endpoint would force $G(\tau)=\pm64$, hence
$j(\tau)=8000$ or $1728$, contradicting $D\notin\{-8,-4\}$.
Uniqueness follows from Lemma~\ref{lem:class-group-two-torsion} and
Proposition~\ref{prop:unbounded-real-root}.
\end{proof}

\begin{proposition}\label{prop:real-roots}
Let $D=-8\ell$, where $\ell\equiv1\pmod8$ is prime.
The two real roots of $P_D^+$ are $\rho_b(D)$ and
$\rho_\infty(D)$, and they satisfy
\[
-128<\rho_b(D)<128<\rho_\infty(D).
\]
Moreover,
\[
\rho_\infty(D)\to+\infty
\qquad\text{as }\ell\to\infty,
\]
and
\[
P_D^+(s)<0
\qquad\text{whenever }\rho_b(D)<s<128.
\]
\end{proposition}

\begin{proof}
Lemma~\ref{lem:class-group-two-torsion} establishes that
$P_D^+$ has exactly two real roots. The preceding
Propositions~\ref{prop:unbounded-real-root} and
\ref{prop:bounded-real-root} identify them and establish
the stated inequalities and asymptotic behavior.

Since $P_D^+$ is monic and separable by
Proposition~\ref{prop:class-poly-integral}, and its
nonreal roots occur in complex-conjugate pairs, for
real $s$ we have
\[
P_D^+(s)
=(s-\rho_b(D))(s-\rho_\infty(D))
\prod_{\substack{P_D^+(\alpha)=0\\\Im\alpha>0}}
|s-\alpha|^2.
\]
Every factor in the product is strictly positive.
If $\rho_b(D)<s<128$, then
$s-\rho_b(D)>0$ while $s-\rho_\infty(D)<0$.
Consequently $P_D^+(s)<0$.
\end{proof}

In particular, $\rho_b(D)<s<128$ implies $(D,P_D^+(s))_\infty=-1$.
Section~\ref{subsec:auxiliary-prime-selection} arranges this inequality
simultaneously with the necessary local splitting conditions.

\subsection{Square factorization modulo the auxiliary prime}
\label{subsec:square-factorization}
\label{subsubsec:cm-deuring-background}

We establish the square factorization modulo $\ell$ by the conjugate-lifting
argument of Elkies \cite[\S2, Prop.~1]{CM_1989__72_2_165_0}
and Jao \cite[\S2, Prop.~2.5]{Jao2005Supersingular};
compare the level-$2$ treatment in \cite[Props.~5.2.3--5.2.4]{Jao2003Supersingular}.
The additional point is to verify distinctness of conjugate CM lifts on
$X_0^+(2)$.

We recall the lifting correspondence in the form needed below. An embedding $\iota:\OO_D\hookrightarrow\mathcal R=\End(\mathcal E)$ into a supersingular endomorphism ring is optimal when $\iota(M_D)\cap\mathcal R=\iota(\OO_D)$; for maximal $\OO_D$ this is automatic. Deuring's lifting theorem lifts an elliptic curve together with a non-scalar endomorphism to characteristic zero \cite[Ch.~13, \S5, Thm.~14]{Lang1987}. Fixing an embedding $\jmath:M_D\hookrightarrow\overline\QQ_\ell$, a CM action is called $\jmath$-normalized if its tangent action is multiplication by $\jmath(\alpha)$ for $\alpha\in\OO_D$. The normalized lifting correspondence identifies the corresponding reduced CM embeddings with characteristic-zero CM liftings having the prescribed tangent action; we use the version in \cite[Prop.~1, proof]{CM_1989__72_2_165_0}.

\begin{definition}\label{def:conjugate-normalized-cm-lifts}
Fix an embedding
\[
\overline{\QQ}\hookrightarrow\overline{\QQ}_\ell
\]
and denote its restriction to $M_D$ by $\jmath$.
For an optimal embedding
$\iota:\OO_D\hookrightarrow\End(\mathcal E)$,
its conjugate embedding is
\[
\overline\iota(x)\coloneqq\iota(\overline x),
\qquad x\in\OO_D.
\]
We denote their corresponding $\jmath$-normalized
Deuring lifts by $E_\iota$ and $E_{\overline\iota}$,
respectively, as in
\S\ref{subsubsec:cm-deuring-background}.
\end{definition}

\begin{definition}\label{def:reduced-distinguished-subgroup}
For an embedding
$\kappa:\OO_D\hookrightarrow\End(\mathcal E)$,
let
\[
C_\kappa\coloneqq
\{P\in\mathcal E[2]:
\kappa(x)P=0
\text{ for all }x\in\mathfrak p_2\}.
\]
\end{definition}

\begin{lemma}\label{lem:conjugate-cm-lifts}
In the notation of Definition~\ref{def:conjugate-normalized-cm-lifts},
if $j(\mathcal E)\ne1728$, then
\[
E_\iota\not\cong E_{\overline\iota}
\]
as elliptic curves in characteristic zero.
\end{lemma}

\begin{proof}
This is precisely the conjugate-lifting distinction proved in
\cite[\S2, proof of Prop.~1]{CM_1989__72_2_165_0};
see also its application to Fricke class polynomials in
\cite[\S2, proof of Prop.~2.5]{Jao2005Supersingular}.
The normalization is essential: the two optimal embeddings
$\iota$ and $\overline\iota$ are lifted using the same fixed
tangent embedding $\jmath$. If their normalized lifts were
isomorphic, an isomorphism would reduce to an automorphism of
$\mathcal E$ intertwining $\iota$ with $\overline\iota$.
Elkies shows that this forces an automorphism whose square is
$-1$, and consequently $j(\mathcal E)=1728$.
The stated hypothesis excludes this possibility.
\end{proof}

\begin{lemma}\label{lem:no-supersingular-fricke-fixed-points}
Let $\ell\equiv1\pmod8$ be prime. Neither $j=1728$ nor
$j=8000$ is supersingular in characteristic $\ell$.
Moreover, no noncuspidal supersingular point of
$X_0(2)(\overline\FF_\ell)$ is fixed by $w_2$.
\end{lemma}

\begin{proof}
The two values are singular moduli of discriminants $-4$ and
$-8$, respectively
(\S\ref{subsubsec:cm-class-polynomial-background}).
Since $\ell\equiv1\pmod8$,
\[
\left(\frac{-4}{\ell}\right)=1,
\qquad
\left(\frac{-8}{\ell}\right)=1.
\]
Thus $\ell$ splits in both $\QQ(i)$ and $\QQ(\sqrt{-2})$.
By Deuring's CM reduction criterion
(\S\ref{subsubsec:cm-deuring-background}), the reductions
of the two corresponding CM curves are ordinary.
A supersingular curve in characteristic $\ell$
cannot have either $j$-invariant.

We now determine the fixed points of $w_2$ on the
noncuspidal locus. The identities established in
\S\ref{subsec:fricke-parametrization},
\[
w_2^*G=\frac{4096}{G},
\qquad
j=\frac{(G+256)^3}{G^2},
\]
are identities of rational functions on the standard model of
$X_0(2)$ over $\ZZ[1/2]$ and remain valid in characteristic
$\ell$. On the noncuspidal locus the Hauptmodul $G$ is
nonzero and finite. If $P$ is fixed by $w_2$ and $g=G(P)$,
then
\[
g=\frac{4096}{g},
\qquad\text{hence}\qquad g=64\ \text{or}\ g=-64,
\]
since $\ell$ is odd. Substitution into the formula for $j$
gives
\[
j(P)=8000\quad\text{or}\quad j(P)=1728.
\]
Both possibilities are ordinary, so such a fixed point cannot
be supersingular.
\end{proof}

\begin{remark}
The distinction between a self-$2$-isogeny and a Fricke-fixed
point is important here. An elliptic curve with $j=-3375$ also
admits cyclic self-$2$-isogenies, but this does not make the
corresponding marked point $(E,C)$ fixed by $w_2$: the Fricke
involution replaces the chosen isogeny by its dual, including its
marked kernel. The fixed-point condition on $X_0(2)$ is the
stronger equation $G=4096/G$, whose only noncuspidal solutions
are $G=\pm64$. Thus $j=-3375$ does not supply an additional
Fricke-fixed point.
\end{remark}

\begin{definition}\label{def:conjugate-lifting-involution}
With the embedding $\overline\QQ\hookrightarrow\overline\QQ_\ell$
fixed in Definition~\ref{def:conjugate-normalized-cm-lifts},
let $P=(E,E[\mathfrak p_2])$ be a distinguished level-$2$ CM
point of discriminant $D$. Choose the $\jmath$-normalized CM
structure on $E$, and reduce it at the place induced by the fixed
embedding into $\overline{\QQ}_\ell$, after a finite extension giving good reduction.
If $\iota$ is the induced optimal embedding on the reduction,
define the \emph{conjugate-lifting partner} $I(P)$ to be the
marked point associated with the $\jmath$-normalized Deuring
lift of $\overline\iota$, equipped with its distinguished
$\mathfrak p_2$-torsion subgroup.
\end{definition}

\begin{proposition}\label{prop:conjugate-pairing-level2}
For $D=-8\ell$ with $\ell\equiv1\pmod8$ prime,
the conjugate-lifting operation $I$ is a well-defined
involution on the distinguished level-$2$ CM points.
It commutes with the Fricke involution and induces a
fixed-point-free involution on their images in $X_0^+(2)$.
Furthermore, each point and its $I$-partner have the same
reduction on $X_0^+(2)$ in characteristic $\ell$.
\end{proposition}

\begin{proof}
Fix a distinguished CM point $P=(E,E[\mathfrak p_2])$.
By the CM reduction and lifting results recalled in
\S\ref{subsubsec:cm-deuring-background}, we may pass to
a finite extension $K/M_D$ over which the CM curve and
its endomorphisms are defined and have good reduction.
Let $\mathfrak L$ be the prime of $K$ above
$\mathfrak p_\ell$ induced by the fixed embedding
$\overline{\QQ}\hookrightarrow\overline{\QQ}_\ell$.
Because $\ell\mid D$, the reduction $\mathcal E$ is
supersingular by Deuring's criterion
(\S\ref{subsubsec:cm-deuring-background}).
The normalized lift of $\iota$ recovers the original CM
pair, while the normalized lift of $\overline\iota$ is its
conjugate-lifting partner.

Since $\ell\ne2$, reduction identifies the
geometric $2$-torsion of a curve with good reduction with
that of its special fiber
\cite[\S2, Lem.~2.4 and its proof]{Jao2005Supersingular}.
The distinguished subgroup
$E[\mathfrak p_2]$ therefore reduces to $C_\iota$.
The prime $\mathfrak p_2$ is the unique prime of $\OO_D$
above $2$ and is fixed by conjugation, so
\[
\overline\iota(\mathfrak p_2)
=\iota(\overline{\mathfrak p_2})
=\iota(\mathfrak p_2),
\qquad C_{\overline\iota}=C_\iota.
\]
Consequently, both $P$ and $I(P)$ reduce to the same
marked point
\[
(\mathcal E,C_\iota)
\in X_0(2)(\overline\FF_\ell).
\]
Their $S$-coordinates have the same
reduction modulo $\mathfrak L$.
The uniqueness of normalized Deuring lifting, together with
$\overline{\overline\iota}=\iota$, shows that $I^2$ is the
identity. Changing the identification of the special fiber
conjugates both embeddings simultaneously and does not change
the isomorphism class of the resulting normalized lift.
Thus $I$ is well-defined on isomorphism classes of marked points.

We next verify compatibility with $w_2$. The quotient
map $E\to E/E[\mathfrak p_2]$ reduces to the quotient by
$C_\iota$, since $\ell\ne2$. Write $\iota_C$ for the CM
embedding induced on $\mathcal E/C_\iota$. The ideal
$\mathfrak p_2$ is conjugation-stable, and the quotient
isogeny is $\OO_D$-linear. Consequently, taking the
conjugate CM embedding and passing to the distinguished
quotient commute: the embedding induced by
$\overline\iota$ on $\mathcal E/C_\iota$ is
$\overline{\iota_C}$.
Moreover, the quotient isogeny in characteristic zero has
nonzero differential, so the induced CM action retains the
same tangent normalization $\jmath$. By uniqueness of
normalized Deuring lifting, the two marked points
$I(w_2(P))$ and $w_2(I(P))$ are isomorphic. Thus
\[
I\circ w_2=w_2\circ I.
\]
In fact, $I$ induces an involution on the Fricke
orbits, equivalently on the roots of $P_D^+$ by
Proposition~\ref{prop:cm-fricke-orbits}.

We show that the induced involution has no fixed
points. By Lemma~\ref{lem:no-supersingular-fricke-fixed-points},
the supersingular reduction $\mathcal E$ cannot have
$j(\mathcal E)=1728$. Lemma~\ref{lem:conjugate-cm-lifts}
therefore gives $E\not\cong E'$, where $E'$ is the
underlying elliptic curve of $I(P)$, so
$I(P)\ne P$.

If $I(P)$ and $P$ nevertheless had the same image
on $X_0^+(2)$, Proposition~\ref{prop:cm-fricke-orbits}
would force
\[
I(P)=w_2(P).
\]
Reduction at $\mathfrak L$ would then imply
\[
(\mathcal E,C_\iota)
=w_2(\mathcal E,C_\iota),
\]
because $I(P)$ and $P$ have the same marked reduction.
This contradicts
Lemma~\ref{lem:no-supersingular-fricke-fixed-points}.
Hence $P$ and $I(P)$ determine distinct points of
$X_0^+(2)$, even though their reductions coincide.
\end{proof}

\begin{proposition}\label{prop:square-mod-ell}
Let $\ell\equiv1\pmod8$ be prime and $D=-8\ell$.
Then the reduction of $P_D^+(X)$ modulo $\ell$ is the
square of a unique monic polynomial in $\FF_\ell[X]$.
The degree of this monic square root is $h(D)/4$.
\end{proposition}

\begin{proof}
By Proposition~\ref{prop:class-poly-integral}, the polynomial
$P_D^+$ is monic with coefficients in $\ZZ$, and its
characteristic-zero roots are the distinct $S$-coordinates of
the distinguished CM points, indexed by $A_D$.
Fix the reduction embedding of
Definition~\ref{def:conjugate-normalized-cm-lifts}.
By Proposition~\ref{prop:conjugate-pairing-level2}, the
operation $I$ induces a fixed-point-free involution on this
root set, and each pair of roots has the same reduction in
$\overline\FF_\ell$.

Choose one root $\alpha$ from each two-element
orbit $\{\alpha,I(\alpha)\}$, and write $\overline\alpha$
for the common reduction of its two members. Then
\[
\overline{P_D^+}(X)
=\prod_{\{\alpha,I(\alpha)\}}
(X-\overline\alpha)^2
\qquad\text{in }\overline\FF_\ell[X].
\]
Thus $\overline{P_D^+}$ has a monic square root in
$\overline\FF_\ell[X]$. This monic square root is unique,
since $\overline\FF_\ell[X]$ is an integral domain and
$\ell$ is odd. Because $\overline{P_D^+}\in\FF_\ell[X]$,
applying the coefficientwise $\ell$-power Frobenius to the
monic square root gives another monic square root of the
same polynomial. Uniqueness forces the square root to be
Frobenius-invariant, so it belongs to $\FF_\ell[X]$.
This proves the asserted square factorization over $\FF_\ell$.

The number of $I$-orbits is half the number of roots.
Since $\deg P_D^+=h(D)/2$ by
Proposition~\ref{prop:class-poly-integral},
the unique monic square root has degree $h(D)/4$.
This is an integer, in agreement with the divisibility
$4\mid h(D)$ established in
Lemma~\ref{lem:class-group-two-torsion}.
\end{proof}

\begin{definition}\label{def:square-root-mod-ell}
For $D=-8\ell$ with $\ell\equiv1\pmod8$ prime,
let $R_D(X)\in\FF_\ell[X]$ denote the unique monic square
root established in Proposition~\ref{prop:square-mod-ell}.
\end{definition}

Thus
\[
P_D^+(X)\equiv R_D(X)^2\pmod\ell.
\]

\section{The dyadic local norm condition}
\label{subsec:dyadic}

We now establish the local condition at $2$ in Theorem~\ref{thm:auxiliary-primes}. First the dyadic class field reduces the problem to at most two rational roots of $P_D^+$. We then identify these roots through ramified CM deformations and show that both can be forced arbitrarily close to $128$.

\begin{definition}\label{def:dyadic-local-notation}
For every prime $\ell\equiv1\pmod8$, retain the notation
\[
D=-8\ell,\qquad M_D=\QQ(\sqrt{-2\ell}),\qquad
A_D=\Cl(\OO_D)/\langle[\mathfrak p_2]\rangle
\]
from \S\ref{subsec:cm-supersingular}. Set
\[
L=\QQ_2(\sqrt{-2}),
\]
and denote by $\sigma$ the nontrivial automorphism of
$L/\QQ_2$.
\end{definition}

\subsection{The dyadic CM class field and local norms}
\label{subsubsec:dyadic-local-class-field}

Since $\ell\equiv1\pmod8$ is a square in
$\ZZ_2^\times$, the quadratic extensions
$\QQ_2(\sqrt D)$ and $L$ are equal. Accordingly,
\[
(D,x)_2=(-2,x)_2\qquad(x\in\QQ_2^\times).
\]
The local norm criterion of
\S\ref{subsubsec:cm-hilbert-symbol-background} therefore
reduces the desired dyadic Hilbert-symbol identity to
membership in $N_{L/\QQ_2}(L^\times)$.

\begin{lemma}\label{lem:norm-group}
The norm group of $L/\QQ_2$ is
\[
N_{L/\QQ_2}(L^\times)=
\bigl\{2^m u:m\in\ZZ,\ u\in\ZZ_2^\times,\
 u\equiv1\text{ or }3\pmod8\bigr\}.
\]
By the local norm criterion, $(-2,x)_2=1$ if and only if $x$ belongs
to this group.
\end{lemma}

\begin{proof}
Put $\pi=\sqrt{-2}$. Since
$N_{L/\QQ_2}(\pi)=2$, every integral power of $2$
is a norm. Moreover,
$\OO_L=\ZZ_2[\pi]$, and the elements of $\OO_L^\times$
are exactly those $a+b\pi$ with $a$ odd. Their norms are
\[
N_{L/\QQ_2}(a+b\pi)=a^2+2b^2
\equiv1\text{ or }3\pmod8.
\]
Conversely, every $u\equiv1\pmod8$ is a square in
$\QQ_2^\times$ and hence a norm. Since
$N_{L/\QQ_2}(1+\pi)=3$, a unit $u\equiv3\pmod8$
is also a norm: the unit $u/3$ is a square. Multiplying
by powers of $2$ gives the asserted group. The Hilbert-symbol
characterization is the local norm criterion
\cite[Ch.~III, \S1.1, Prop.~1]{SerreCourseArithmetic};
compare \S\ref{subsubsec:cm-hilbert-symbol-background}.
\end{proof}

We next pass to the field generated by the Fricke
CM coordinates. The CM reciprocity law established in
Lemma~\ref{lem:cm-reciprocity-level2} gives a useful
splitting statement at $2$.

\begin{definition}\label{def:dyadic-fricke-class-field}
Let $H_D$ be the Hilbert class field of $M_D$, and denote
by
\[
K_D^+=H_D^{\langle\operatorname{Art}_D
([\mathfrak p_2])\rangle}
\]
the fixed field of the order-$2$ Artin element attached
to the ramified prime $\mathfrak p_2$.
\end{definition}

\begin{proposition}
\label{prop:dyadic-completion}
Every root of $P_D^+$ lies in $K_D^+$. For each prime
$\mathfrak P$ of $K_D^+$ above $2$, there is an isomorphism
of $2$-adic fields
\[
(K_D^+)_{\mathfrak P}\cong L.
\]
Consequently, after choosing $\mathfrak P$, the roots of
$P_D^+$ may all be viewed in one copy of $L$.
\end{proposition}

\begin{proof}
By Lemma~\ref{lem:cm-reciprocity-level2}, the stabilizer
of each root of $P_D^+$ in $\Gal(H_D/M_D)$ is precisely
$\langle\operatorname{Art}_D([\mathfrak p_2])\rangle$.
This proves the first assertion.

The extension $H_D/M_D$ is unramified at every finite
prime, and the arithmetic Frobenius of $\mathfrak p_2$
is its Artin class $[\mathfrak p_2]$; see
\S\ref{subsubsec:cm-hilbert-class-field-background} and
\cite[Ch.~II, Thm.~4.3]{Silverman1994AdvancedTI}.
Its image in
\[
\Gal(K_D^+/M_D)\cong A_D
\]
is trivial, so $\mathfrak p_2$ splits completely in
$K_D^+/M_D$. The local degree is therefore $1$:
\[
(K_D^+)_{\mathfrak P}\cong(M_D)_{\mathfrak p_2}
=\QQ_2(\sqrt{-2\ell})=L.
\]
The last equality follows because $\ell\equiv1\pmod8$
is a square in $\QQ_2^\times$.
\end{proof}

\begin{proposition}
\label{prop:dyadic-root-bound}
Under a fixed embedding $K_D^+\hookrightarrow L$, the
local involution $\sigma$ acts on the $A_D$-labels of the
roots of $P_D^+$ by
\[
a\mapsto\delta a^{-1}
\]
for some $\delta\in A_D$. Hence $P_D^+$ has at
most two roots in $\QQ_2$.
\end{proposition}

\begin{proof}
The extension $H_D/\QQ$ is generalized dihedral by
\S\ref{subsubsec:cm-hilbert-class-field-background}. Since inversion
fixes $[\mathfrak p_2]$, the subgroup fixing $K_D^+$
is normal in $\Gal(H_D/\QQ)$. It follows that
\[
\Gal(K_D^+/\QQ)\cong A_D\rtimes\langle c\rangle,
\qquad cac^{-1}=a^{-1},
\]
where $c$ is complex conjugation. The decomposition group
at $\mathfrak P\mid2$ has order $2$, by
Proposition~\ref{prop:dyadic-completion}, and has trivial
intersection with $A_D$, because $\mathfrak p_2$ splits
completely over $M_D$. Its nonidentity element therefore
belongs to the nontrivial coset of $A_D$ and acts on the
regular $A_D$-set of roots as a generalized-dihedral
reflection $a\mapsto\delta a^{-1}$.

A fixed label satisfies $a^2=\delta$. If one solution
$a_0$ exists, the complete solution set is
$a_0A_D[2]$. Lemma~\ref{lem:class-group-two-torsion}
gives $\#A_D[2]=2$, so at most two labels are fixed.
The fixed field of $\sigma$ in $L$ is $\QQ_2$, proving
the assertion.
\end{proof}

\begin{corollary}\label{cor:dyadic-paired-norms}
For a non-CM rational parameter $s$, every nontrivial
$\sigma$-orbit of roots contributes a norm from $L$ to
the factorization of $P_D^+(s)$. Thus the dyadic
Hilbert symbol is determined entirely by the at most
two $\QQ_2$-rational roots.
\end{corollary}

\begin{proof}
The parameter $s$ is non-CM, hence $P_D^+(s)\ne0$.
For each two-element orbit $\{\alpha,\sigma(\alpha)\}$,
\[
(s-\alpha)(s-\sigma(\alpha))
=N_{L/\QQ_2}(s-\alpha).
\]
Factoring the monic polynomial $P_D^+$ into its
$\sigma$-orbits gives the claim in
$\QQ_2^\times/N_{L/\QQ_2}(L^\times)$.
\end{proof}

\subsection{Ramified CM deformation theory}
\label{subsec:hmrl-background}
We recall the deformation-theoretic results used in
Section~\ref{subsec:dyadic}, specializing to the prime $2$ the
formal CM theory of Herrero--Menares--Rivera-Letelier
\cite[\S\S2.5--2.7 and 4--5]{herrero2021padicdistributioncmpoints}.
The underlying ingredients are Lubin--Tate deformation theory
\cite[Thm.~3.1]{LubinTate1966}, Gross's theory of canonical
and quasi-canonical CM liftings \cite[Prop.~2.1, \S3, and Prop.~5.3]{Gross1986},
and the canonical-subgroup theory of Katz
\cite[Thm.~3.10.7]{Katz1973}. We distinguish throughout between
fixed points in the framed deformation space, their images in the
moduli space of elliptic curves, and the additional level-$2$
data considered later.

\subsubsection{The supersingular formal group and its deformation space}

\begin{definition}\label{def:hmrl-base-formal-group}
Let
\[
e/\FF_4:\qquad y^2+y=x^3,
\]
and put
\[
R=\End_{\overline{\FF}_2}(e),\qquad
B=R\otimes_\ZZ\QQ.
\]
We fix an identification of $R$ with the Hurwitz maximal order
in the definite quaternion algebra
\[
B\cong\left(\frac{-1,-1}{\QQ}\right).
\]
Let $F_e$ be the formal group of $e$, and write
\[
\mathcal R_e=\End(F_e),\qquad
\mathcal B_e=\mathcal R_e\otimes_{\ZZ_2}\QQ_2,
\qquad
\mathcal G_e=\mathcal R_e^\times.
\]
We denote the homomorphism induced by restriction to the
formal group by
\[
\psi:R\otimes_\ZZ\ZZ_2\to\mathcal R_e.
\]
\end{definition}

The quaternionic description of the special fiber
is classical; see \cite[Chs.~11 and 42]{Voight2021} for the
Hurwitz order and \cite[\S2.6]{herrero2021padicdistributioncmpoints}
for the comparison with the formal endomorphism ring.

\begin{proposition}\label{prop:hmrl-formal-endomorphisms}
The formal group $F_e$ has height $2$, and $\mathcal B_e$
is the quaternion division algebra over $\QQ_2$, with unique
maximal order $\mathcal R_e$. Moreover, $\psi$ is an
isomorphism of $\ZZ_2$-algebras.
\end{proposition}

The comparison with the formal endomorphism ring
is detailed in \cite[\S2.6, following Lem.~2.5]
{herrero2021padicdistributioncmpoints}. We henceforth identify
$R\otimes\ZZ_2$ with $\mathcal R_e$ through $\psi$.

\begin{definition}
\label{def:hmrl-framed-deformation}
Let $A$ be a complete Noetherian local
$W(\FF_4)$-algebra with maximal ideal
$\mathfrak m_A$ and residue field $\kappa$,
where $\kappa$ is an algebraic extension
of $\FF_4$. A \emph{framed deformation} of $F_e$
over $A$ is a pair $(\mathcal F,\alpha)$, where
$\mathcal F$ is a one-dimensional formal
$\ZZ_2$-module over $A$ and
\[
\alpha:
\mathcal F\otimes_A\kappa
\xrightarrow{\sim}
F_e\otimes_{\FF_4}\kappa
\]
is an isomorphism of formal $\ZZ_2$-modules. The isomorphism $\alpha$ is called \emph{the framing}.
\end{definition}

Two framed deformations $(\mathcal F,\alpha)$
and $(\mathcal F',\alpha')$ are isomorphic if
there exists an isomorphism
$h:\mathcal F\to\mathcal F'$ over $A$ satisfying
\[
\alpha'\circ\overline h=\alpha,
\]
where $\overline h$ denotes reduction modulo
$\mathfrak m_A$.

We write $\operatorname{Def}_{F_e}(A)$ for
the set of isomorphism classes of framed
deformations of $F_e$ over $A$.

The framing identifies the special
fiber of a deformation with the fixed formal
group $F_e$. In fact, it allows
endomorphisms of the special fiber of any
deformation to be regarded as elements of
$\mathcal R_e=\End(F_e)$.

\begin{theorem}[Lubin--Tate deformation space]
\label{thm:hmrl-lubin-tate}
The framed deformation functor of $F_e$
is pro-represented by
\[
W(\FF_4)[[u]].
\]
Consequently, there is a universal framed
deformation
\[
(\mathcal F^{\mathrm{univ}},\alpha^{\mathrm{univ}})
\]
over $W(\FF_4)[[u]]$ such that, for every
complete local coefficient ring $A$ as above,
specialization of $u$ induces a functorial
bijection
\[
\begin{aligned}
\mathfrak m_A
&\xrightarrow{\sim}
\operatorname{Def}_{F_e}(A),\\
a&\mapsto
\left[
\mathcal F^{\mathrm{univ}}
\widehat{\otimes}_{u\mapsto a}A,
\alpha_a^{\mathrm{univ}}
\right].
\end{aligned}
\]
\end{theorem}

\begin{remark}
    Here the universal family and its framing are
understood after the appropriate base change
of residue fields.
\end{remark}

This is the height-two case of
Lubin--Tate deformation theory
\cite[Thm.~3.1]{LubinTate1966}.
More explicitly, Herrero--Menares--Rivera-Letelier
construct a universal height-two formal
$\ZZ_2$-module $\mathcal F^*(u)$ over
$\ZZ_2[[u]]$ and obtain the parametrization
\cite[\S2.5, (2.5)]
{herrero2021padicdistributioncmpoints}.
After choosing an isomorphism
\[
\eta:
\overline{\mathcal F^*(0)}
\otimes_{\FF_2}\FF_4
\xrightarrow{\sim}F_e,
\]
the corresponding parametrization for $F_e$
is given by
\[
a\mapsto
[\mathcal F^*(a),\eta].
\]
The existence of the required identification
over $\FF_4$ follows from
\cite[Lem.~2.5 and \S2.6]
{herrero2021padicdistributioncmpoints}.

\begin{definition}\label{def:hmrl-deformation-discs}
For every finite extension
$K/\QQ_{2^2}$ inside $\overline{\QQ}_2$,
write
\[
X_e(\OO_K)=\operatorname{Def}_{F_e}(\OO_K).
\]
The specialization parametrization of
Theorem~\ref{thm:hmrl-lubin-tate}
identifies $X_e(\OO_K)$ with the
maximal ideal of $\OO_K$.
Passing to the direct limit over these
extensions and then completing with respect
to the deformation-parameter metric gives
the framed deformation disc
$\widehat{\mathcal D}_e$.
Under the universal deformation coordinate,
it is identified with the open $2$-adic disc
\[
\{u\in\CC_2:|u|_2<1\},
\]
viewed as the $\CC_2$-valued points of the
open rigid-analytic disc over $\QQ_{2^2}$.

Let $\mathcal D_e$ denote the supersingular
residue disc in the moduli space of elliptic
curves corresponding to $e$.
\end{definition}

The group
\[
\mathcal G_e=\operatorname{Aut}(F_e)
\]
acts on framed deformations by changing
the framing:
\[
g\cdot[\mathcal F,\alpha]
=
[\mathcal F,g\circ\alpha],
\qquad g\in\mathcal G_e.
\]
This action extends to
$\widehat{\mathcal D}_e$ by rigid-analytic
automorphisms
\cite[Lem.~2.6(i)]
{herrero2021padicdistributioncmpoints}.

\begin{lemma}[Fixed points and liftable automorphisms]
\label{lem:hmrl-fixed-point-criterion}
Let $x=[\mathcal F,\alpha]$ be a framed
deformation of $F_e$ over $A$, and let
$g\in\mathcal G_e$.

Then $g\cdot x=x$ if and only if there
exists an automorphism
$h\in\operatorname{Aut}_A(\mathcal F)$
such that
\[
g=\alpha\circ\overline h\circ\alpha^{-1}.
\]
Moreover, such an automorphism $h$ is unique.
\end{lemma}

This is the fixed-point criterion
of \cite[Lem.~2.4]
{herrero2021padicdistributioncmpoints}.
Thus a fixed point of $g$ is precisely a
framed deformation on which the special-fiber
automorphism $g$ lifts to characteristic zero,
with its reduction identified through the
chosen framing.

To pass from formal groups to
elliptic curves, we use the deformation-theoretic
equivalence recalled in
\cite[\S2.7]{herrero2021padicdistributioncmpoints}.
It identifies framed deformations of $F_e$
with framed deformations of the supersingular
elliptic curve $e$. On elliptic curves, the
framing is an isomorphism
\[
\iota:\overline{\mathcal E}\xrightarrow{\sim}e
\]
of special fibers, and its restriction to
the formal group gives $\alpha$.

Under this equivalence, forgetting the elliptic
framing defines a map
\[
\Pi_e:
\widehat{\mathcal D}_e
\to
\mathcal D_e.
\]

Explicitly, this map sends the framed
deformation class $[(\mathcal E,\iota)]$
to the isomorphism class $[\mathcal E]$
of its underlying elliptic curve.

More precisely, the restriction
homomorphism
\[
\operatorname{Aut}(e)
\to
\operatorname{Aut}(F_e)=\mathcal G_e
\]
induces an action of $\operatorname{Aut}(e)$
on the framed deformation space, and the
forgetful projection identifies the moduli
disc with the corresponding quotient:
\[
\mathcal D_e
\simeq
\operatorname{Aut}(e)
\backslash\widehat{\mathcal D}_e.
\]
Thus
\[
\Pi_e(g\cdot x)=\Pi_e(x)
\qquad
(g\in\operatorname{Aut}(e)).
\]
The quotient is taken by the automorphisms
of the elliptic curve $e$, not by all
automorphisms of its formal group.

\begin{proposition}
\label{prop:hmrl-deformation-projection}
The group $\mathcal G_e$ acts on
$\widehat{\mathcal D}_e$ by rigid-analytic
automorphisms. The projection $\Pi_e$ is
continuous, and $j\circ\Pi_e$ is represented,
in a deformation coordinate, by a convergent
$2$-adic power series.

For the supersingular curve
$e:y^2+y=x^3$, the map
$j\circ\Pi_e$ is a ramified analytic
covering of degree $12$.
\end{proposition}

The analytic assertions follow from
\cite[Lem.~2.6(i) and Thm.~2.7]
{herrero2021padicdistributioncmpoints}.
Indeed, $\operatorname{Aut}(e)$ has order $24$,
and its central subgroup $\{\pm1\}$ acts
trivially on the framed deformation space.
The generic degree of the forgetful map is
therefore $24/2=12$.

Distinct framed deformations
may represent the same elliptic curve, while
convergence in $\widehat{\mathcal D}_e$
implies convergence of the corresponding
$j$-invariants.

The analytic projection concerns
elliptic curves without marked level structure.
Continuity of the associated level-$2$ Fricke
coordinates will be established separately
in Section~\ref{subsec:dyadic}.

\subsubsection{Gross lattices and formal CM fixed points}

We use the zero-trace lattice and fixed-point
construction of
\cite[\S4.1, definitions preceding (4.1), and
Lemmas~4.1 and 4.5]{herrero2021padicdistributioncmpoints},
which build on Gross's description of CM liftings
\cite[Prop.~2.1, \S3, and Prop.~5.3]{Gross1986}.

\begin{definition}\label{def:hmrl-gross-lattices}
The \emph{Gross lattice} associated with $e$ is
\[
L(e)=\{\varphi\in\ZZ+2R:
\operatorname{trd}(\varphi)=0\}.
\]

For $m\ge1$, let
\[
V_m(e)=\{\varphi\in L(e):\nrd(\varphi)=m\}
\]
Their $2$-adic counterpart is
\[
\mathcal L_e=
\{\varphi\in\ZZ_2+2\mathcal R_e:
\trd(\varphi)=0\}.
\]
Let $\mathcal L_{e,\mathrm f}\subseteq\mathcal L_e$
consist of the elements $\varphi$ for which
$-\nrd(\varphi)$ represents a fundamental $2$-adic
discriminant, in the sense of
\cite[\S4.1, preceding Lem.~4.1]
{herrero2021padicdistributioncmpoints}.
For $\varphi\in\mathcal L_{e,\mathrm f}$, write
\[
K_\varphi=\QQ_2(\varphi)\subset\mathcal B_e.
\]
\end{definition}

Since $\trd(\varphi)=0$, the reduced
characteristic polynomial of $\varphi$ gives
\[
\varphi^2=-\nrd(\varphi).
\]
Thus $K_\varphi$ is a quadratic field isomorphic to
$\QQ_2(\sqrt{-\nrd(\varphi)})$.

\begin{definition}\label{def:hmrl-unit-function}
For $\varphi\in\mathcal L_{e,\mathrm f}$, let
\[
g_\varphi=U_e(\varphi)
\]
denote the unit associated with $\varphi$ by the explicit
unit function of
\cite[Lem.~4.1]{herrero2021padicdistributioncmpoints}.
\end{definition}

\begin{lemma}\label{lem:hmrl-unit-function}
For every $\varphi\in\mathcal L_{e,\mathrm f}$,
one has
\[
g_\varphi\in\mathcal G_e\cap K_\varphi,
\qquad
\ZZ_2[g_\varphi]=\mathcal O_{K_\varphi}.
\]
\end{lemma}

Fixing $g_\varphi$ is equivalent
to lifting the full ring of integers of the embedded
quadratic field, rather than merely a nonmaximal order.

\begin{definition}\label{def:hmrl-fixed-point-set}
For $\varphi\in\mathcal L_{e,\mathrm f}$, let
\[
\operatorname{Fix}_e(\varphi)=
\{x\in\widehat{\mathcal D}_e:
 g_\varphi\cdot x=x\}.
\]
\end{definition}

For a formal group $\mathcal F$ over
a characteristic-zero coefficient ring $A$,
write
\[
D_{\mathcal F}:
\End_A(\mathcal F)\to A
\]
for the tangent-action homomorphism,
characterized in a formal coordinate by
\[
h(X)\equiv D_{\mathcal F}(h)X
\pmod{X^2}.
\]

If $x=[\mathcal F,\alpha]$ is fixed by
$g_\varphi$, Lemma~
\ref{lem:hmrl-fixed-point-criterion}
identifies $g_\varphi$ with the reduction
of a unique automorphism
$\widetilde g_\varphi$ of $\mathcal F$.
Since
\[
\ZZ_2[g_\varphi]=\OO_{K_\varphi},
\]
the corresponding lifted action determines
a continuous ring homomorphism
\[
\delta:\OO_{K_\varphi}
\to\OO_{\overline{\QQ}_2},
\qquad
\delta(g_\varphi)
=D_{\mathcal F}(\widetilde g_\varphi).
\]
The reduction of $\delta$ agrees with the
tangent action of the embedded order on
$F_e$. Conversely, the normalized lifting
correspondence constructs a unique framed
deformation from each such compatible
$\delta$; see
\cite[Prop.~4.3]
{herrero2021padicdistributioncmpoints}.

\begin{proposition}\label{prop:hmrl-cm-fixed-points}
For every $\varphi\in\mathcal L_{e,\mathrm f}$,
the points in $\operatorname{Fix}_e(\varphi)$ correspond
bijectively to continuous ring homomorphisms
\[
\delta:\mathcal O_{K_\varphi}
\to\mathcal O_{\overline{\QQ}_2}
\]
whose reductions agree with the prescribed action of
$\mathcal O_{K_\varphi}$ on the tangent space of $F_e$.
Each such homomorphism determines a unique framed CM
lifting defined over the ring of integers of
\[
\QQ_{2^2}\bigl(\delta(g_\varphi)\bigr),
\]
where $\QQ_{2^2}$ is the unramified quadratic extension
of $\QQ_2$.
\end{proposition}

This is the maximal-order case of HMRL's
formal-module lifting correspondence. Its interpretation in
terms of canonical liftings is discussed in
\cite[Rem.~4.4]{herrero2021padicdistributioncmpoints}
and \cite[Prop.~2.1]{Gross1986}.

\begin{lemma}\label{lem:hmrl-fixed-point-invariance}
Let $\varphi,\varphi'\in\mathcal L_{e,\mathrm f}$.
\begin{enumerate}
\item If $K_\varphi/\QQ_2$ is ramified, then
$\#\operatorname{Fix}_e(\varphi)=2$; if it is
unramified, then $\#\operatorname{Fix}_e(\varphi)=1$.
\item If $\QQ_2(\varphi)=\QQ_2(\varphi')$
as embedded subfields of $\mathcal B_e$, then
\[
\operatorname{Fix}_e(\varphi)=
\operatorname{Fix}_e(\varphi').
\]
\end{enumerate}
\end{lemma}

The two assertions are the ramified/unramified
fixed-point count and embedded-field invariance from
\cite[Lem.~4.5(ii), (iv)]
{herrero2021padicdistributioncmpoints}. Replacing an element by a scalar multiple that remains in
$\mathcal L_{e,\mathrm f}$ and spans the same embedded
quadratic field leaves its fixed-point set unchanged. The
membership condition is necessary because the unit function
is only defined on $\mathcal L_{e,\mathrm f}$.

\subsubsection{The global-to-local CM correspondence}

The fixed-point formula of
\cite[Thm.~4.2]{herrero2021padicdistributioncmpoints}
is an equality of CM divisors, with multiplicities. We record
its consequence for their supports, which is the form needed
here.

\begin{theorem}\label{thm:hmrl-global-local-cm}
Let $D<0$ be a fundamental imaginary-quadratic
discriminant for which $2$ is inert or ramified in the
associated quadratic field. The CM points of
discriminant $D$ in $\mathcal D_e$ are precisely the
projections under $\Pi_e$ of the fixed points associated
with
\[
\phi\in V_{|D|}(e),
\]
where $\phi$ is viewed in $\mathcal L_{e,\mathrm f}$
through $\psi$. Every such projected fixed point has CM
by the maximal order of discriminant $D$.
\end{theorem}

\subsubsection{Continuous branches for the discriminant $-8$}

\begin{definition}\label{def:hmrl-discriminant-eight-sphere}
Let
\[
L=\QQ_2(\sqrt{-2}),\qquad
\mathscr S_8(e)=
\{\varphi\in\mathcal L_e:\nrd(\varphi)=8\}.
\]
\end{definition}

The local discriminant $-8$ is fundamental,
and $\mathscr S_8(e)$ is the corresponding zero-trace
sphere in the sense of
\cite[\S5.1, (5.2)]{herrero2021padicdistributioncmpoints}.
Since $-\nrd(\varphi)=-8$ for every
$\varphi\in\mathscr S_8(e)$, we have
\[
\mathscr S_8(e)\subseteq\mathcal L_{e,\mathrm f}.
\]
Moreover, every such $\varphi$ generates a ramified
quadratic subfield of $\mathcal B_e$ isomorphic to
$L=\QQ_2(\sqrt{-2})$.

Since every $\varphi\in\mathscr S_8(e)$
has reduced trace zero and reduced norm $8$,
it satisfies $\varphi^2=-8$. Thus the elements
of $\mathscr S_8(e)$ may be viewed as integral
quaternionic square roots of $-8$. The following
result, specialized from
\cite[Prop.~5.4(ii)]{herrero2021padicdistributioncmpoints},
associates to each such square root two distinct
points of the Lubin--Tate deformation disc,
corresponding to its two normalized CM liftings,
and asserts that these points vary continuously
with the quaternionic square root.

\begin{proposition}\label{prop:hmrl-continuous-branches}
There exist two continuous maps
\[
f_+,f_-:\mathscr S_8(e)\to
\widehat{\mathcal D}_e
\]
such that for every $\varphi\in\mathscr S_8(e)$,
\[
f_+(\varphi)\ne f_-(\varphi),
\qquad
\operatorname{Fix}_e(\varphi)=
\{f_+(\varphi),f_-(\varphi)\}.
\]
Consequently, if $\varphi_n\to\varphi_0$ in
$\mathscr S_8(e)$, then
\[
f_\pm(\varphi_n)\to
f_\pm(\varphi_0).
\]
\end{proposition}

\begin{proof}
We follow the argument of
\cite[Proof of Prop.~5.4(ii)]
{herrero2021padicdistributioncmpoints}.
Let $\varpi$ be a uniformizer of
$\mathcal R_e$. For each
$\varphi_0\in\mathscr S_8(e)$, put
\[
C(\varphi_0)=
\left\{
\varphi\in\mathscr S_8(e):
\varphi\varphi_0^{-1}
\in 1+\varpi^3\mathcal R_e
\right\}.
\]
By \cite[Lem.~5.5]
{herrero2021padicdistributioncmpoints},
there exists a continuous map
\[
g_{\varphi_0}:C(\varphi_0)
\to\mathcal G_e
\]
such that
\[
g_{\varphi_0}(\varphi)\,
\varphi_0\,
g_{\varphi_0}(\varphi)^{-1}
=\varphi.
\]
Consequently, conjugation equivariance
of the fixed-point construction gives
\[
\operatorname{Fix}_e(\varphi)
=
g_{\varphi_0}(\varphi)\cdot
\operatorname{Fix}_e(\varphi_0).
\]

The sets $C(\varphi_0)$ are
both open and closed in $\mathscr S_8(e)$,
and any two such sets are either
disjoint or equal. Moreover,
\[
C(-\varphi_0)=-C(\varphi_0),
\qquad
C(\varphi_0)\cap C(-\varphi_0)
=\varnothing.
\]
Since $\mathscr S_8(e)$ is compact,
there is a finite subset
$\Phi\subseteq\mathscr S_8(e)$
such that
\[
\left\{
C(\varphi_0),C(-\varphi_0):
\varphi_0\in\Phi
\right\}
\]
is a partition of $\mathscr S_8(e)$.

For each $\varphi_0\in\Phi$,
choose an ordering
\[
\operatorname{Fix}_e(\varphi_0)
=\{x_{\varphi_0}^+,x_{\varphi_0}^-\}.
\]
These points are distinct by
Lemma~\ref{lem:hmrl-fixed-point-invariance},
since $\QQ_2(\varphi_0)/\QQ_2$
is ramified.

On $C(\varphi_0)$, define
\[
f_\pm(\varphi)=
g_{\varphi_0}(\varphi)\cdot
x_{\varphi_0}^\pm,
\]
and on $C(-\varphi_0)$, define
\[
f_\pm(\varphi)=
g_{\varphi_0}(-\varphi)\cdot
x_{\varphi_0}^\pm.
\]
The latter definition is valid because
\[
\operatorname{Fix}_e(\varphi)
=
\operatorname{Fix}_e(-\varphi)
\]
by Lemma~\ref{lem:hmrl-fixed-point-invariance}.

On each member of the partition,
the two functions are continuous by
the continuity of $g_{\varphi_0}$
and the action of $\mathcal G_e$
on $\widehat{\mathcal D}_e$
\cite[Lem.~2.6(ii)]
{herrero2021padicdistributioncmpoints}.
Since the partition is finite and
its members are both open and closed,
the functions patch together to give
continuous maps
\[
f_+,f_-:\mathscr S_8(e)
\to\widehat{\mathcal D}_e.
\]
Conjugation preserves the fixed-point
sets and acts bijectively on them.
Therefore, for every
$\varphi\in\mathscr S_8(e)$,
\[
f_+(\varphi)\ne f_-(\varphi),
\qquad
\operatorname{Fix}_e(\varphi)
=
\{f_+(\varphi),f_-(\varphi)\},
\]
as required.
\end{proof}

\begin{definition}\label{def:hmrl-continuous-branches}
Fix a pair of continuous maps furnished by
Proposition~\ref{prop:hmrl-continuous-branches} and
denote them by $x_e^+$ and $x_e^-$, respectively.
\end{definition}

For each
$\varphi\in\mathscr S_8(e)$,
the points $x_e^+(\varphi)$ and
$x_e^-(\varphi)$ are isomorphism
classes of framed deformations.
They correspond, in some order, to the
two normalized embeddings of
$\OO_{K_\varphi}$ into
$\OO_{\overline{\QQ}_2}$.

The superscripts $+$ and $-$ specify a
chosen continuous labeling furnished by
\cite[Prop.~5.4(ii)]{herrero2021padicdistributioncmpoints}; they do not
constitute a canonical ordering of the
two tangent embeddings.

\subsubsection{Katz's valuation and canonical subgroups}

We use the characteristic-$2$ normalization of
Katz's valuation from
\cite[\S4A]{HMRL2020}, based on the Hasse-invariant
and canonical-subgroup theory of
\cite[\S3.10]{Katz1973}.

\begin{definition}\label{def:hmrl-katz-valuation}
Let $E/\CC_2$ be an elliptic curve with good
supersingular reduction at $2$, and let $\omega$
generate the module of invariant differentials
of a smooth integral model over $\OO_{\CC_2}$.
Let $E_4$ denote the normalized Eisenstein
series of weight $4$, regarded as an algebraic
modular form in the sense of Katz, with
$q$-expansion
\[
E_4(q)=1+240\sum_{n\ge1}\sigma_3(n)q^n,
\qquad
\sigma_3(n)=\sum_{d\mid n}d^3.
\]
The notation $E_4(E,\omega)$ denotes its
evaluation on the pair $(E,\omega)$.
With $\operatorname{ord}_2(2)=1$, define
\emph{Katz's valuation} by
\[
v_2(E)=\frac14\operatorname{ord}_2
\bigl(E_4(E,\omega)\bigr).
\]
The \emph{canonical-subgroup region} is
\[
\mathcal N_2=
\left\{E\in\mathcal D_e:v_2(E)<\frac23\right\}.
\]
\end{definition}

Since $E_4^3=j\Delta$ and the modular
discriminant $\Delta(E,\omega)$ is a $2$-adic
unit for good reduction, we have
\[
v_2(E)=\frac1{12}\operatorname{ord}_2(j(E)).
\]
Consequently, the canonical-subgroup region
can equivalently be described as
\[
\mathcal N_2=
\left\{E\in\mathcal D_e:
\operatorname{ord}_2(j(E))<8\right\}.
\]

Two integral generators of invariant differentials
differ by a unit, so $v_2(E)$ is independent of this
choice. The same assertion is false for an arbitrary
rescaling of $\omega$ by a nonunit.

Katz's canonical-subgroup theory
\cite[Thms.~3.1 and 3.10.7(1)]{Katz1973},
combined with the valuation normalization and
comparison established in
\cite[\S4A, Lem.~4.6 and Prop.~A.1(i)]{HMRL2020},
gives the following specialization to $p=2$.

\begin{theorem}[Katz's canonical subgroup at $2$]
\label{thm:katz-canonical-two}
Every elliptic curve in $\mathcal N_2$ has a uniquely
determined canonical cyclic subgroup of order $2$.
\end{theorem}

\begin{definition}\label{def:hmrl-canonical-branch}
For $E\in\mathcal N_2$, denote its canonical subgroup
by $H(E)\subset E[2]$. The \emph{canonical branch} of
the $2$-Hecke correspondence is
\[
t(E)=E/H(E).
\]
\end{definition}

The valuation of a ramified CM point with maximal
local endomorphism order is determined by
\cite[Lem.~4.9]{HMRL2020}; compare
\cite[Lem.~4.9 and Thm.~4.11(i)]
{herrero2021padicdistributioncmpoints}.

\begin{proposition}
\label{prop:hmrl-ramified-cm-valuation}
If $E$ is a formal CM point with maximal CM by the ring
of integers of a ramified quadratic extension of $\QQ_2$,
then
\[
v_2(E)=\frac12<\frac23.
\]
This applies to formal CM by
$\QQ_2(\sqrt{-2})$, so $E$ lies in $\mathcal N_2$.
\end{proposition}

\begin{proof}
Let $K/\QQ_2$ be the ramified quadratic
extension giving the formal CM of $E$,
and let $\mathfrak d$ be its fundamental
$2$-adic discriminant. In the notation of
\cite[\S4.3]{herrero2021padicdistributioncmpoints},
the hypothesis that the local endomorphism
ring is $\OO_K$ means that
$E\in\Lambda_{\mathfrak d}$.

For a ramified fundamental
$2$-adic discriminant $\mathfrak d$,
the corresponding region
$\mathcal A_{\mathfrak d}$ in
\cite[\S4.3]{herrero2021padicdistributioncmpoints}
is defined by
\[
\mathcal A_{\mathfrak d}
=
\left\{E:v_2(E)=\frac12\right\}.
\]
By \cite[Thm.~4.11(i)]
{herrero2021padicdistributioncmpoints},
\[
\Lambda_{\mathfrak d}
\subseteq\mathcal A_{\mathfrak d}.
\]
Consequently,
\[
v_2(E)=\frac12<\frac23,
\]
so $E\in\mathcal N_2$. Since
$\QQ_2(\sqrt{-2})/\QQ_2$ is ramified,
the final assertion follows.
\end{proof}

Finally, the canonical branch is analytic on its
domain by the Eichler--Shimura analytic relation
\cite[Thm.~B.1]{HMRL2020}; see also
\cite[Lem.~4.7]{herrero2021padicdistributioncmpoints}.

\begin{proposition}\label{prop:hmrl-analytic-canonical-quotient}
The map $t$ is rigid analytic on $\mathcal N_2$.
Consequently, in a family of deformations remaining in
$\mathcal N_2$, both $j(E)$ and $j(t(E))$ vary
continuously.
\end{proposition}

\begin{proof}
By \cite[Lem.~4.7]
{herrero2021padicdistributioncmpoints},
which recalls
\cite[Thm.~B.1]{HMRL2020},
the canonical branch $t$ of the
$2$-Hecke correspondence is given by
a finite sum of Laurent series, each
converging on $\mathcal N_2$.
Consequently, $t$ is rigid analytic
on $\mathcal N_2$.

Since the $j$-invariant is
an analytic function on the moduli
space of elliptic curves, both
\[
E\mapsto j(E)
\qquad\text{and}\qquad
E\mapsto j(t(E))
\]
are analytic on $\mathcal N_2$,
and hence continuous. Therefore,
in any continuous family of
deformations contained in
$\mathcal N_2$, both $j(E)$ and
$j(t(E))$ vary continuously.
\end{proof}
\subsection{Quaternionic CM points and their Fricke coordinates}
\label{subsubsec:dyadic-quaternionic-cm}

The formal deformation theory needed in this
subsection was recalled in
\S\ref{subsec:hmrl-background}. The specific results invoked here are
Propositions~\ref{prop:hmrl-cm-fixed-points} and
\ref{prop:hmrl-ramified-cm-valuation},
Theorem~\ref{thm:hmrl-global-local-cm}, and
Lemma~\ref{lem:hmrl-fixed-point-invariance}. The
additional issue here is to identify the canonical order-$2$
subgroup with the distinguished CM subgroup used in the
Fricke class polynomial.

\begin{definition}\label{def:dyadic-quaternion-units}
In the Hurwitz order $R=\End_{\overline\FF_2}(e)$ fixed
in Definition~\ref{def:hmrl-base-formal-group}, choose
pure quaternion units $i,j,k$ satisfying
\[
i^2=j^2=k^2=-1,\qquad ij=k=-ji,
\]
and let
\[
e_0=1,\qquad e_1=i,\qquad e_2=j,\qquad e_3=k.
\]
We use the standard description
\[
R=\ZZ\left[i,j,\frac{1+i+j+k}{2}\right].
\]
\end{definition}

The elementary properties of the Hurwitz order
used below follow from its reduced norm, which on
$B^0=\QQ i\oplus\QQ j\oplus\QQ k$ is the sum of
three squares; see \cite[Chs.~11 and 42]{Voight2021}.

We seek two quaternionic CM embeddings of discriminant
$D$ whose associated Fricke coordinates are rational over
$\QQ_2$ but distinct. Rationality will be obtained from
symmetries interchanging the two normalized CM liftings:
an automorphism of reduced norm $1$ for the first
embedding and an isogeny of reduced norm $2$ for the
second. To ensure distinctness on the Fricke quotient,
we choose the embeddings so that they cannot be related
by conjugation by an element of either reduced norm.
The following construction realizes these requirements.

\begin{definition}\label{def:dyadic-gross-vectors}
Choose representations
\[
\ell=c^2+d^2=a^2+2b^2
\]
with $a,b,c,d\in\ZZ$, and put
\[
\begin{aligned}
\beta_{1,\ell}&=(c+d)i+(c-d)j,\\
\beta_{2,\ell}&=ai+aj+2bk,\\
\phi_{i,\ell}&=2\beta_{i,\ell}\qquad(i=1,2),\\
K_{i,\ell}&=\QQ_2(\phi_{i,\ell})\subset\mathcal B_e.
\end{aligned}
\]
When $\ell$ is understood, we abbreviate
$\beta_{i,\ell}$ and $\phi_{i,\ell}$ to
$\beta_i$ and $\phi_i$, respectively.
\end{definition}

The representations exist for
$\ell\equiv1\pmod8$ by the splitting criteria for
$\QQ(i)$ and $\QQ(\sqrt{-2})$; see
\S\ref{subsubsec:cm-ring-class-background} and
\cite[Thm.~9.4]{Cox2013}. Direct calculation gives
\[
\beta_i^2=-2\ell,\qquad
\trd(\phi_i)=0,\qquad
\nrd(\phi_i)=8\ell=|D|.
\]
As $\phi_i\in2R$, each $\phi_i$ lies in
$V_{|D|}(e)\subset L(e)$, and its image under
$\psi$ lies in $\mathcal L_{e,\mathrm f}$. Moreover,
\[
K_{i,\ell}\cong\QQ_2(\sqrt{-2\ell})\cong L.
\]
These are isomorphisms of abstract local fields;
$K_{1,\ell}$ and $K_{2,\ell}$ are not identified
as embedded subfields of $\mathcal B_e$.

\begin{definition}\label{def:dyadic-branch-coordinates}
For each $i\in\{1,2\}$, choose an ordering
\[
\operatorname{Fix}_e(\phi_i)
=\{x_i^+,x_i^-\}
\]
of the two framed CM fixed points
associated with $\phi_i$.
Such points exist and are distinct by
Lemma~\ref{lem:hmrl-fixed-point-invariance},
since $K_{i,\ell}/\QQ_2$ is ramified.

Write
\[
E_i^\pm=\Pi_e(x_i^\pm).
\]
Once the distinguished level-$2$
subgroups of these CM curves have been
identified, their Fricke coordinates
will be denoted by $\rho_i^\pm$.
\end{definition}

\begin{definition}\label{def:dyadic-cm-prime-torsion}
For a formal CM elliptic curve $E$ with a maximal local
action of $\OO_K$, where $K/\QQ_2$ is ramified
quadratic, let $\mathfrak p_K$ be the maximal ideal
of $\OO_K$. For a uniformizer $\varpi_K$ of $\OO_K$,
write
\[
E[\mathfrak p_K]
=\ker\bigl([\varpi_K]:E[2]\to E[2]\bigr).
\]
This subgroup is independent of the uniformizer,
since multiplication by a unit of $\OO_K$ acts
invertibly on the torsion.
\end{definition}

\begin{lemma}
\label{lem:canonical-cm-subgroup}
Let $E$ be a formal CM point with maximal local CM
by the ring of integers $\OO_K$ of a ramified quadratic
extension $K/\QQ_2$. Then
\[
E[\mathfrak p_K]=H(E).
\]
\end{lemma}

\begin{proof}
By Proposition~\ref{prop:hmrl-ramified-cm-valuation},
$v_2(E)=1/2<2/3$, so $H(E)$ exists by
Theorem~\ref{thm:katz-canonical-two}.
The element $2$ is a unit multiple of
$\varpi_K^2$ for a uniformizer $\varpi_K$ of
$\OO_K$. Since the formal group has maximal
$\OO_K$-action, the kernel of $[\varpi_K]$ on
$E[2]$ has order $2$. The $2$-power torsion of an
elliptic curve with supersingular special fiber lies
in its formal group, so this is the subgroup defined
in Definition~\ref{def:dyadic-cm-prime-torsion}.

In the ramified maximal-order case, the analysis of the
canonical subgroup in \cite[Lem.~4.13]{herrero2021padicdistributioncmpoints}
and the proof of \cite[Thm.~4.11(i)]{herrero2021padicdistributioncmpoints}
identifies this CM-stable order-$2$ subgroup with
$H(E)$. This is the ramified CM instance of the
canonical-subgroup correspondence developed in
\cite[\S4]{HMRL2020}; compare
\cite[Thm.~3.10.7]{Katz1973}.
\end{proof}

\begin{proposition}\label{prop:dyadic-cm-root-realization}
The framed points $x_i^\pm$ project to elliptic
curves of CM discriminant $D$ with good supersingular
reduction at $2$. Their distinguished global
$\mathfrak p_2$-subgroups coincide with their
canonical subgroups, and their corresponding Fricke
coordinates are roots of $P_D^+$.
\end{proposition}

\begin{proof}
Theorem~\ref{thm:hmrl-global-local-cm} applies because
$\phi_i\in V_{|D|}(e)$ and $D$ is fundamental. Thus
$E_i^\pm$ has maximal CM by $\OO_D$, and its reduction
is $e$. Its local formal endomorphism order is
$\OO_{K_{i,\ell}}$, by
Proposition~\ref{prop:hmrl-cm-fixed-points} and
Lemma~\ref{lem:hmrl-unit-function}.

The completion $\OO_D\otimes\ZZ_2$ is precisely this
maximal local CM order, and the ramified global prime
$\mathfrak p_2$ maps to its maximal ideal. Hence
Lemma~\ref{lem:canonical-cm-subgroup} gives
\[
E_i^\pm[\mathfrak p_2]=H(E_i^\pm).
\]
Each marked point
$(E_i^\pm,E_i^\pm[\mathfrak p_2])$ is therefore one
of the distinguished level-$2$ CM points defining
$P_D^+$ in Definition~\ref{def:class-polynomial}.
\end{proof}

\begin{definition}\label{def:dyadic-fricke-branch-values}
For $i=1,2$, set
\[
\widetilde E_i^\pm
=(E_i^\pm,H(E_i^\pm)),\qquad
\rho_i^\pm=S(\widetilde E_i^\pm).
\]
\end{definition}

We next show that the two framed CM branches
attached to each $\phi_i$ have the same Fricke coordinate.
The two identifications use different quaternionic
symmetries: an automorphism of norm $1$ in the first
case and a canonical $2$-isogeny of norm $2$ in the second.

\subsubsection{Quaternionic symmetries and the two rational roots}
\label{subsubsec:rational-dyadic-roots}

\begin{lemma}[First quaternionic symmetry]
\label{lem:first-quaternionic-symmetry}
The two branches attached to $\phi_1$ have the same
Fricke coordinate:
\[
\rho_1^+=\rho_1^-.
\]
\end{lemma}

\begin{proof}
Conjugation by $k\in R^\times$ satisfies
\[
k\beta_1k^{-1}=-\beta_1,
\qquad k\phi_1k^{-1}=-\phi_1.
\]
It follows that $k$ normalizes the embedded
quadratic field $K_{1,\ell}$ and induces
its nontrivial automorphism.

Since $k\in R^\times=\operatorname{Aut}(e)$,
its restriction to $F_e$ belongs to
$\mathcal G_e$. It therefore acts on
the framed deformation space by changing
the framing:
\[
k\cdot[\mathcal F,\alpha]
=
[\mathcal F,k\circ\alpha].
\]

Under the normalized lifting correspondence,
changing the framing by $k$ conjugates
the reduction of the lifted CM action.
Since
\[
k\phi_1k^{-1}=-\phi_1,
\]
the resulting action on the two normalized
tangent embeddings of $K_{1,\ell}$
is their nontrivial permutation.

By Proposition~
\ref{prop:hmrl-cm-fixed-points},
these two embeddings determine precisely
the two framed fixed points associated
with $\phi_1$. Consequently,
\[
k\cdot x_1^+=x_1^-,
\qquad
k\cdot x_1^-=x_1^+.
\]

On the other hand, $k$ is an automorphism
of the elliptic curve $e$ itself.
By the quotient description of $\Pi_e$
in Subsection~\ref{subsec:hmrl-background},
the forgetful projection is invariant
under this action. Hence
\[
\begin{aligned}
E_1^+
&=\Pi_e(x_1^+)\\
&=\Pi_e(k\cdot x_1^+)\\
&=\Pi_e(x_1^-)
=E_1^-.
\end{aligned}
\]
The canonical subgroup is intrinsic to the elliptic
curve, and Proposition~\ref{prop:dyadic-cm-root-realization}
identifies it with the distinguished CM subgroup.
Consequently the marked level-$2$ points agree, and
applying $S$ gives the assertion.
\end{proof}

\begin{lemma}[Second quaternionic symmetry]
\label{lem:second-quaternionic-symmetry}
The two branches attached to $\phi_2$ have the same
Fricke coordinate:
\[
\rho_2^+=\rho_2^-.
\]
\end{lemma}

\begin{proof}
Consider $q_0=i-j\in R$. Direct calculation gives
\[
\nrd(q_0)=2,
\qquad q_0\beta_2q_0^{-1}=-\beta_2,
\qquad q_0\phi_2q_0^{-1}=-\phi_2.
\]
We claim that the canonical quotient of $E_2^+$,
with an appropriate framing of its special fiber,
realizes the opposite normalized CM branch.

The elliptic curve $e$ is supersingular. Its
finite group scheme $e[2]$ has $a$-number $1$, and
its unique subgroup scheme of rank $2$ is the kernel
of relative Frobenius. The degree-$2$ endomorphism
$q_0$ has a kernel of that order, so
\[
\ker(q_0)=\ker(\operatorname{Fr}_e).
\]

The canonical subgroup of $E_2^+$
specializes to this same connected subgroup.

Let
\[
\psi:E_2^+\to
E'=E_2^+/H(E_2^+)
\]
be the canonical quotient isogeny.

Choose an elliptic-curve framing
\[
\iota_+:
\overline{E_2^+}\xrightarrow{\sim}e
\]
corresponding to the framed deformation
$x_2^+$.

Under this framing, the reduction of
$\psi$ and the endomorphism $q_0:e\to e$
have the same kernel. Since two
isogenies with the same kernel have
isomorphic targets, there exists
an isomorphism
\[
\iota':
\overline{E'}\xrightarrow{\sim}e
\]
such that
\[
\iota'\circ\overline\psi
\circ\iota_+^{-1}=q_0.
\]

We equip $E'$ with this target framing.
With these framings, transport of endomorphisms
through the reduction of $\psi$ is
identified
with conjugation by $q_0$ in
$\mathcal B_e$.

Let $B$ denote the local CM endomorphism of the formal
group of $E_2^+$ corresponding to $\beta_2$. Because
the canonical subgroup is its $\mathfrak p_{K_{2,\ell}}$
-torsion, it is stable under the maximal local CM
order. Thus $B$ induces an endomorphism $B'$ of the
formal group of $E'$ satisfying
\[
B'\circ\psi=\psi\circ B.
\]
The generic-fiber isogeny has nonzero differential,
so differentiating at the identity yields
\[
dB'=dB.
\]
Under the chosen target framing, however, the
reduction of $B'$ is
\[
q_0\beta_2q_0^{-1}=-\beta_2.
\]
Accordingly, the endomorphism with framed reduction
$+\beta_2$ is $-B'$, whose tangent scalar is $-dB$.
The two embeddings of $K_{2,\ell}$ into
$\overline\QQ_2$ are distinguished by the sign of
the image of $\beta_2$; the quotient therefore has
the conjugate tangent embedding.

Uniqueness in the normalized CM lifting correspondence
(Proposition~\ref{prop:hmrl-cm-fixed-points}) now gives
\[
E'=E_2^+/H(E_2^+)\cong E_2^-.
\]
The dual kernel is again the distinguished
$\mathfrak p_2$-subgroup, since
$\mathfrak p_2^2=(2)$; compare the ideal-isogeny
calculation in Proposition~\ref{prop:cm-fricke-orbits}.
Hence the two marked points are Fricke partners:
\[
w_2(\widetilde E_2^+)\cong\widetilde E_2^-.
\]
Since $S$ is $w_2$-invariant by
Lemma~\ref{lem:fricke-invariance}, their $S$-values
are equal.
\end{proof}

\begin{definition}\label{def:dyadic-exceptional-root-values}
Denote the common coordinates furnished by the two
preceding lemmas by
\[
\rho_i=\rho_i^+=\rho_i^-,\qquad i=1,2.
\]
\end{definition}

To prove that these are distinct roots, it
suffices to exclude the small-degree conjugacies
between the two quaternionic embeddings. We record
the required elementary feature of the Hurwitz order.

\begin{lemma}
\label{lem:small-norm-hurwitz}
The elements of reduced norm $1$ in $R$ are the
$24$ Hurwitz units
\[
\pm1,\ \pm i,\ \pm j,\ \pm k,
\qquad \frac{\pm1\pm i\pm j\pm k}{2},
\]
with independent choices of signs in the latter family.
Up to multiplication by $-1$, every element of reduced
norm $2$ is of the form $e_r\pm e_s$ for $0\le r<s\le3$. Conjugation by an
element of reduced norm $1$ or $2$ acts on $B^0=\QQ i\oplus\QQ j\oplus\QQ k$ as a
signed permutation of the three coordinates.
\end{lemma}

\begin{proof}
Every element of the Hurwitz order can be written as
$x_0+x_1i+x_2j+x_3k$, with the coordinates either all
integral or all in $\ZZ+1/2$, and its reduced norm is
$x_0^2+x_1^2+x_2^2+x_3^2$; see
\cite[Ch.~11]{Voight2021}. Norm $1$ gives either
one integral coordinate $\pm1$ or four half-integral
coordinates $\pm1/2$. These are the stated $24$ units.
Norm $2$ in the integral case requires exactly two
coordinates equal to $\pm1$; no half-integral solution
exists, since the sum of four odd squares is
$4\pmod8$, not $8\pmod8$.

For the resulting finite list of norm-$1$ and
norm-$2$ elements, direct quaternion multiplication
sends each of $i,j,k$ to one of $\pm i,\pm j,\pm k$,
with distinct images. Thus conjugation is a signed
permutation and preserves the number of zero
coordinates in $B^0$.
\end{proof}

\begin{lemma}
\label{lem:distinctness-dyadic-roots}
The roots $\rho_1$ and $\rho_2$ are distinct.
\end{lemma}

\begin{proof}
Suppose $\rho_1=\rho_2$, and choose one branch for
each $i$. Equality of their $S$-coordinates means
that the marked points $\widetilde E_1$ and
$\widetilde E_2$ have the same image in $X_0^+(2)$,
by Lemma~\ref{lem:fricke-invariance}. Consequently,
either
\[
\widetilde E_1\cong\widetilde E_2
\qquad\text{or}\qquad
\widetilde E_2\cong w_2(\widetilde E_1).
\]
The underlying characteristic-zero curves have CM
by the maximal order of discriminant $D=-8\ell$;
they are not the Fricke branch points of discriminants
$-4$ and $-8$, as established in
Lemma~\ref{lem:no-supersingular-fricke-fixed-points}
and \S\ref{subsec:fricke-parametrization}.

In the first case, an isomorphism of the CM curves,
transported to the common reduction $e$ through the
chosen framings, induces a unit $g\in R^\times$ of
reduced norm $1$. Since both local CM embeddings are
maximal and $\phi_1^2=\phi_2^2=-8\ell$, transport of
CM endomorphisms identifies $\phi_1$ with
$\pm\phi_2$; hence
\[
g\beta_1g^{-1}=\pm\beta_2.
\]
In the second case, composing the canonical quotient
isogeny of $E_1$ with an isomorphism to $E_2$ and
reducing to $e$ gives an endomorphism $g\in R$ of
reduced norm $2$. The same transport of the two
maximal CM actions yields
\[
g\beta_1g^{-1}=\pm\beta_2,
\]
now with $g^{-1}$ taken in $B^\times$.

Either case contradicts Lemma~\ref{lem:small-norm-hurwitz}.
Indeed,
\[
\beta_1=(c+d)i+(c-d)j
\]
has a zero $k$-coordinate, whereas
\[
\beta_2=ai+aj+2bk
\]
has no zero coordinate. Both $a$ and $b$ are
nonzero because $\ell=a^2+2b^2$ is an odd prime.
A signed permutation cannot carry $\beta_1$ to
$\pm\beta_2$. Thus $\rho_1\ne\rho_2$.
\end{proof}

\begin{corollary}\label{cor:dyadic-roots}
The roots $\rho_1$ and $\rho_2$ are precisely the two
roots of $P_D^+$ in $\QQ_2$. Every other root belongs
to a two-element orbit under $\Gal(L/\QQ_2)$.
\end{corollary}

\begin{proof}
Choose the two normalized tangent embeddings
\[ \delta_i^\pm:\OO_{K_{i,\ell}}\to\OO_{\overline\QQ_2}\]
corresponding to $x_i^\pm$ by
Proposition~\ref{prop:hmrl-cm-fixed-points}. Their
images lie in $L$, and the embeddings differ by
$\sigma$. Let $U=\QQ_{2^2}L$. This is the compositum
of a ramified and an unramified quadratic extension;
$\sigma$ has a unique extension
$\widetilde\sigma\in\Gal(U/\QQ_{2^2})$.

By Proposition~\ref{prop:hmrl-cm-fixed-points}, the
two framed liftings are defined over $\OO_U$, and
normalized lifting is functorial under
$\widetilde\sigma$. Because $\widetilde\sigma$ fixes
$\QQ_{2^2}$, it fixes the residue field $\FF_4$ and
preserves the framing. Uniqueness therefore gives
\[
\widetilde\sigma(x_i^+)=x_i^-,
\qquad
\widetilde\sigma(x_i^-)=x_i^+.
\]
The projection to elliptic curves and the rational
modular function $S$ are Galois-equivariant, so
$\sigma(\rho_i^+)=\rho_i^-$. The two quaternionic
symmetry lemmas give
$\rho_i^+=\rho_i^-=\rho_i$; hence
$\sigma(\rho_i)=\rho_i$. By
Proposition~\ref{prop:dyadic-completion}, these
coordinates belong to $L$, and thus
$\rho_i\in L^\sigma=\QQ_2$.

Lemma~\ref{lem:distinctness-dyadic-roots} shows that
they are distinct, while
Proposition~\ref{prop:dyadic-root-bound} allows at
most two rational roots. They therefore exhaust the
fixed roots.
\end{proof}

\subsection{Ring class fields and dyadic concentration}
\label{subsubsec:dyadic-concentration}

We now arrange that the two rational roots
approach the discriminant-$-8$ CM value. The limiting
configuration is already visible in the Hurwitz order
and the Fricke parametrization of
\S\ref{subsec:fricke-parametrization}.

The reference point is the discriminant-$-8$ CM point of
\S\ref{subsec:fricke-parametrization}, whose distinguished $2$-isogeny
has Fricke coordinate $128$.
\begin{definition}\label{def:dyadic-limit-vector}
Put
\[
\beta_0=i+j,\qquad \phi_0=2\beta_0.
\]
Then $\phi_0\in\mathscr S_8(e)$ in the notation of
Definition~\ref{def:hmrl-discriminant-eight-sphere}.
\end{definition}

Indeed, $\beta_0^2=-2$ and
$\nrd(\phi_0)=8$. The corresponding CM deformation
has fundamental discriminant $-8$ and $j=8000$.
Since this CM order has class number $1$, quotienting
by its distinguished prime above $2$ preserves the
isomorphism class. The corresponding Fricke invariant
is therefore $S=128$, as computed in
\S\ref{subsec:fricke-parametrization}.

\begin{definition}\label{def:dyadic-ring-class-fields}
For $n\ge2$, let $H_{i,n}$ be the ring class field
of the order $\ZZ+2^n\ZZ[i]$ in $\QQ(i)$, and let
$H_{-2,n}$ be the ring class field of the order
$\ZZ+2^n\ZZ[\sqrt{-2}]$ in $\QQ(\sqrt{-2})$.
Set
\[
T_n=\QQ(\zeta_8)H_{i,n}H_{-2,n}.
\]
\end{definition}

\begin{lemma}
\label{lem:ring-class-splitting}
The extension $T_n/\QQ$ is finite Galois and
ramified only at $2$. If an odd prime $\ell$ splits
completely in $T_n$, it admits representations
\[
\ell=c^2+d^2=a^2+2b^2
\]
with $2^n\mid d$ and $2^n\mid b$.
\end{lemma}

\begin{proof}
Ring class fields are Galois over $\QQ$, with
generalized-dihedral Galois group over their imaginary
quadratic base fields, and are ramified only at primes
dividing their conductor or the discriminant of the
base field; see
\S\ref{subsubsec:cm-ring-class-background} and
\cite[\S9A, construction of ring class fields,
and Lem.~9.3]{Cox2013}. All three
composita in the definition of $T_n$ are therefore
Galois and ramified only at $2$.

Complete splitting in $\QQ(\zeta_8)$ gives
$\ell\equiv1\pmod8$. Complete splitting in the
ring class field of $\ZZ+2^n\ZZ[i]$ implies that
$\ell$ is represented by its principal norm form,
so $\ell=c^2+2^{2n}d_0^2$. Similarly, the order
$\ZZ+2^n\ZZ[\sqrt{-2}]$ gives
$\ell=a^2+2^{2n+1}b_0^2$. Taking
$d=2^n d_0$ and $b=2^n b_0$ proves the claim.
\end{proof}

\begin{definition}\label{def:dyadic-normalized-vectors}
For $\ell$ splitting completely in $T_n$, choose
$u_\ell\in\ZZ_2^\times$ with $u_\ell^2=\ell$.
For each $i=1,2$, let
\[
\widetilde\phi_{i,\ell}
=u_\ell^{-1}\phi_{i,\ell}.
\]
\end{definition}

\begin{lemma}
\label{lem:dyadic-vector-approximation}
The normalized vectors lie in $\mathscr S_8(e)$.
As $n\to\infty$, both $\widetilde\phi_{1,\ell}$
and $\widetilde\phi_{2,\ell}$ approach $\phi_0$
$2$-adically, uniformly for primes $\ell$ splitting
completely in $T_n$. Moreover, normalization does not
change either associated formal CM fixed-point set.
\end{lemma}

\begin{proof}
The equality $u_\ell^2=\ell$ gives
$\nrd(\widetilde\phi_{i,\ell})=8$.
Because $u_\ell^{-1}\in\ZZ_2^\times$, multiplication
by $u_\ell^{-1}$ preserves the lattice
$\mathcal L_e$ and the condition of fundamental local
discriminant. Thus both normalized vectors belong to
$\mathscr S_8(e)$.

Choose the signs of $a$ and $c$ in
Lemma~\ref{lem:ring-class-splitting} as follows. From
$\ell=c^2+d^2$ and $2^n\mid d$,
\[
\left(\frac{c}{u_\ell}\right)^2
=1-\left(\frac{d}{u_\ell}\right)^2
\equiv1\pmod{2^{2n}}.
\]
For $n\ge2$, this implies
$c/u_\ell\equiv\pm1\pmod{2^{2n-1}}$; choose the
sign so that the plus sign holds. Likewise,
\[
\left(\frac{a}{u_\ell}\right)^2
=1-2\left(\frac{b}{u_\ell}\right)^2
\equiv1\pmod{2^{2n+1}},
\]
so the sign of $a$ may be chosen to give
$a/u_\ell\equiv1\pmod{2^{2n}}$.

The corresponding differences are
\[
\begin{aligned}
\widetilde\phi_{1,\ell}-\phi_0
 &=2\left[\left(\frac{c}{u_\ell}-1\right)(i+j)
  +\frac{d}{u_\ell}(i-j)\right],\\
\widetilde\phi_{2,\ell}-\phi_0
 &=2\left[\left(\frac{a}{u_\ell}-1\right)(i+j)
  +2\frac{b}{u_\ell}k\right].
\end{aligned}
\]
Their coefficients tend to zero uniformly as $n$
increases: the $d/u_\ell$ and $b/u_\ell$ terms have
valuation at least $n$, while
\[
v_2(c/u_\ell-1)\ge2n-1,
\qquad
v_2(a/u_\ell-1)\ge2n.
\]
This proves uniform convergence in the compact
$2$-adic lattice $\mathcal L_e$.

Finally,
\[
\QQ_2(\widetilde\phi_{i,\ell})
=\QQ_2(\phi_{i,\ell})
\]
as embedded subfields of $\mathcal B_e$.
Lemma~\ref{lem:hmrl-fixed-point-invariance},
which is HMRL's
\cite[Lem.~4.5(iv)]{herrero2021padicdistributioncmpoints},
therefore gives
\[
\operatorname{Fix}_e(\widetilde\phi_{i,\ell})
=\operatorname{Fix}_e(\phi_{i,\ell}).
\]
\end{proof}

\begin{lemma}
\label{lem:dyadic-fricke-continuity}
Near $\phi_0$ on $\mathscr S_8(e)$, the Fricke
coordinates associated with each of the two continuous
HMRL branches are continuous functions of the Gross
vector, and both take the value $128$ at $\phi_0$.
\end{lemma}

\begin{proof}
The continuous maps $x_e^\pm$ are supplied by
Proposition~\ref{prop:hmrl-continuous-branches} and
Definition~\ref{def:hmrl-continuous-branches}. Their
projections under $\Pi_e$ are continuous by
Proposition~\ref{prop:hmrl-deformation-projection}.
At the limiting vector $\phi_0$, both projections have
CM by the maximal order of discriminant $-8$, hence
$j=8000$. Proposition~\ref{prop:hmrl-ramified-cm-valuation}
places both branches in the canonical-subgroup region,
and Proposition~\ref{prop:hmrl-analytic-canonical-quotient}
shows that their canonical quotients vary continuously.
The limiting quotients also have $j=8000$ by the
class-number-one calculation above.

The rational expression from
\S\ref{subsec:fricke-parametrization} is
\[
S=\frac{j_1j_2-767(j_1+j_2)-25228800}
        {j_1+j_2+191025}.
\]
At $(j_1,j_2)=(8000,8000)$ its denominator is
$207025$, an odd $2$-adic unit, and the value of the
expression is $128$. It therefore defines an analytic
function in a neighborhood of this pair of $j$-values.
By Lemma~\ref{lem:canonical-cm-subgroup}, the canonical
subgroup agrees with the distinguished CM subgroup
throughout the ramified maximal-CM locus. Consequently,
the composite of each continuous HMRL branch with
$\Pi_e$, the canonical quotient, and this rational
expression is continuous at $\phi_0$, with value $128$.
\end{proof}

\begin{proposition}
\label{prop:dyadic-concentration}
For every integer $N\ge1$ there is an integer
$n(N)\ge2$ such that, whenever $\ell$ splits completely
in $T_{n(N)}$, the two rational roots $\rho_1,\rho_2$
satisfy
\[
v_2(\rho_i-128)\ge N\qquad(i=1,2).
\]
The integer $n(N)$ is independent of $\ell$.
\end{proposition}

\begin{proof}
By Lemma~\ref{lem:dyadic-fricke-continuity}, for any
prescribed $N$ there is a neighborhood of $\phi_0$
on which each of the two Fricke-coordinate functions
lies in $128+2^N\ZZ_2$. By
Lemma~\ref{lem:dyadic-vector-approximation}, there is
an integer $n(N)$ such that both normalized Gross
vectors lie in this neighborhood for every prime
splitting completely in $T_{n(N)}$. By Lemma~\ref{lem:dyadic-vector-approximation},
normalization preserves the fixed-point sets.
Thus, for each $i=1,2$,
\[
\begin{aligned}
\{x_e^+(\widetilde\phi_{i,\ell}),
  x_e^-(\widetilde\phi_{i,\ell})\}
&=\operatorname{Fix}_e(
  \widetilde\phi_{i,\ell})\\
&=\operatorname{Fix}_e(\phi_{i,\ell})\\
&=\{x_i^+,x_i^-\}.
\end{aligned}
\]
Here the first equality is valid because
$\widetilde\phi_{i,\ell}\in\mathscr S_8(e)$.

Although the two orderings need not agree,
the quaternionic symmetry lemmas show that
both fixed points associated with $\phi_i$
have the same Fricke coordinate $\rho_i$.
Consequently, both continuous branch
functions take the value $\rho_i$ at
$\widetilde\phi_{i,\ell}$.

Both values therefore
belong to $128+2^N\ZZ_2$, uniformly in $\ell$.
\end{proof}

\subsection{The dyadic Hilbert-symbol condition}
\label{subsubsec:dyadic-symbol}

\begin{proposition}
\label{prop:dyadic-symbol}
For every non-CM $s\in\QQ\cap(-128,128)$ there is an
integer $n_s\ge2$ such that complete splitting of
$\ell$ in $T_{n_s}$ implies
\[
(D,P_D^+(s))_2=1.
\]
\end{proposition}

\begin{proof}
Since $s\ne128$, the number
$r=v_2(s-128)$ is finite. Choose
$N\ge\max\{1,r+3\}$, and take
$n_s=n(N)$ as in Proposition~\ref{prop:dyadic-concentration}.
Then
\[
v_2\left(\frac{\rho_i-128}{s-128}\right)
\ge N-r\ge3
\qquad(i=1,2).
\]
It follows that
\[
\frac{s-\rho_i}{s-128}
=1-\frac{\rho_i-128}{s-128}
\in1+8\ZZ_2=\ZZ_2^{\times2}.
\]
Thus $s-\rho_1$ and $s-\rho_2$ have the same
square class as $s-128$, and their product is a
square in $\QQ_2^\times$, hence a norm from $L$.

By Corollary~\ref{cor:dyadic-roots}, every other
root occurs in a two-element orbit under $\sigma$;
by Corollary~\ref{cor:dyadic-paired-norms}, each
such orbit contributes a norm. As $s$ is non-CM,
$P_D^+(s)\ne0$, and factorization of the monic
polynomial therefore gives
\[
P_D^+(s)\in N_{L/\QQ_2}(L^\times).
\]
The local norm criterion
(\S\ref{subsubsec:cm-hilbert-symbol-background}) and the
identity $\QQ_2(\sqrt D)=L$ yield the desired
Hilbert symbol.
\end{proof}

\begin{remark}
    Note that in the above proposition, the dyadic norm condition holds for every non-CM rational Fricke coordinate $s \in (-128, 128)$, without any asusmption on its $2$-adic integrality or its reduction on the Fricke quotient. The choice of splitting depth absorbs the dependence on $v_2(s-128)$.
\end{remark}

\section{Simultaneous auxiliary-prime selection}
\label{subsec:auxiliary-prime-selection}

It remains to impose the dyadic splitting
condition, prescribed splitting at finitely many odd
primes, and the real inequality $P_D^+(s)<0$ at once.
The real-root analysis in
Proposition~\ref{prop:real-roots} reduces the third
requirement to $\rho_b(D)<s$. This inequality is
controlled by a logarithmic coordinate for split
prime ideals of $F=\QQ(\sqrt2)$, as in the
Hecke-character argument of Jao
\cite[\S3]{Jao2005Supersingular}.

\begin{definition}\label{def:dyadic-hecke-angle}
Let $F=\QQ(\sqrt2)$ and $\varepsilon=3+2\sqrt2$.
For a nonzero integral ideal $\mathfrak a$ of $F$,
choose a totally positive generator $\pi$ and put
\[
\theta(\mathfrak a)
=\frac{\log(\pi/\pi')}{2\log\varepsilon}
\pmod\ZZ\quad\in\RR/\ZZ,
\]
where $'$ denotes the nontrivial automorphism of
$F/\QQ$. Set
\[
\lambda(\mathfrak a)=e^{2\pi i\theta(\mathfrak a)}.
\]
\end{definition}

This is well-defined because $F$ has narrow
class number $1$ and its totally positive units are
$\varepsilon^m$. Replacing $\pi$ by
$\varepsilon^m\pi$ changes $\theta$ by an integer.
The character $\lambda$ is a unitary Hecke character.
Writing $c=\pi/\log\varepsilon$, its formula on
principal ideals is
\[
\lambda((\alpha))
=\operatorname{sgn}(N_{F/\QQ}(\alpha))
\left|\frac{\alpha}{\alpha'}\right|^{ic}.
\]
The sign accounts for units of negative norm. On
the totally positive identity component, the
archimedean exponents of $\lambda$ are
$(ic,-ic)$, and no nonzero power of $\lambda$ is
an imaginary power of the absolute norm.

\begin{lemma}
\label{lem:angular-equidistribution}
Let $T/\QQ$ be a finite Galois extension ramified
only at $2$, containing $F$. Let $M$ be an odd
positive integer, let $r\in(\ZZ/M\ZZ)^\times$,
and let $J\subset\RR/\ZZ$ be a nonempty open
interval. There are infinitely many rational primes
$\ell$ splitting completely in $T$, satisfying
$\ell\equiv r\pmod M$, for which some prime
$\mathfrak l\mid\ell$ of $F$ has
$\theta(\mathfrak l)\in J$.
\end{lemma}

\begin{proof}
Because $T$ is ramified only at $2$ and
$\QQ(\zeta_M)$ only at primes dividing the odd
integer $M$, their intersection is $\QQ$: a
nontrivial intersection would be unramified at
every finite rational prime. Thus
\[
T\cap\QQ(\zeta_M)=\QQ.
\]
For each integer $k$ and each Dirichlet character
$\chi\pmod M$, consider the Hecke character of $T$
\[
\Psi_{k,\chi}
=(\lambda\circ N_{T/F})^k
 (\chi\circ N_{T/\QQ}),
\]
on ideals coprime to the ramified primes and to $M$.
If $k\ne0$, its continuous archimedean exponents,
above the two real embeddings of $F$, are nonparallel.
Therefore $\Psi_{k,\chi}$ is neither trivial nor an
imaginary power of the absolute norm. The finite-order
Dirichlet twist does not affect these exponents.
If $k=0$ but $\chi\ne1$, the character is still
nontrivial: the cyclotomic field cut out by $\chi$
is disjoint from $T$. It is not an imaginary norm
power, since it has finite order and is nontrivial.

The prime ideal theorem for Hecke characters now
gives
\[
\sum_{N\mathfrak P\le X}
\Psi_{k,\chi}(\mathfrak P)\log N\mathfrak P
=\begin{cases}
X+o(X),&(k,\chi)=(0,1),\\
o(X),&(k,\chi)\ne(0,1),
\end{cases}
\]
where $\mathfrak P$ runs over the unramified prime
ideals of $T$ outside the fixed finite set; see
\cite[Ch.~XV]{Lang1994} for the Hecke prime ideal
theorem. This is the same analytic mechanism used in
\cite[\S3]{Jao2005Supersingular}, with the finite
splitting condition incorporated by passing to $T$.

By orthogonality of Dirichlet characters, the sum
restricted by $N\mathfrak P\equiv r\pmod M$
therefore satisfies
\[
\sum_{\substack{N\mathfrak P\le X\\
N\mathfrak P\equiv r\; (\mathrm{mod}\,M)}}
\lambda(N_{T/F}\mathfrak P)^k\log N\mathfrak P
=\begin{cases}
\dfrac{X}{\varphi(M)}+o(X),&k=0,\\
o(X),&k\ne0.
\end{cases}
\]
For $M=1$, the same formula holds with the trivial
character as the sole summand. The weighted Weyl
criterion gives equidistribution of
$\theta(N_{T/F}\mathfrak P)$ in $\RR/\ZZ$ among
these prime ideals. Consequently, those lying in
$J$ make a positive main-term contribution.

Prime ideals of $T$ of residue degree at least $2$
over $\QQ$ contribute only
$O_T(X^{1/2}\log X)$ to these weighted sums, and
therefore do not affect the main term. Thus
infinitely many contributing primes $\mathfrak P$
have degree $1$ over $\QQ$. For such a prime,
$\ell=N_{T/\QQ}\mathfrak P$ is rational and
$\ell\equiv r\pmod M$. Because $T/\QQ$ is Galois,
residue degree $1$ implies complete splitting at
$\ell$. If $\mathfrak l=\mathfrak P\cap\OO_F$,
then $N_{T/F}\mathfrak P=\mathfrak l$ and
$\theta(\mathfrak l)\in J$, proving the claim.
\end{proof}

\begin{proof}[Proof of Theorem~\ref{thm:auxiliary-primes}]
Fix $s$ and $\Sigma$, and let
$M=\prod_{q\in\Sigma}q$, with $M=1$ if
$\Sigma$ is empty. For each $q\in\Sigma$, choose
$r_q\in(\ZZ/q\ZZ)^\times$ satisfying
\[
\left(\frac{r_q}{q}\right)
=\left(\frac{-2}{q}\right).
\]
The Chinese remainder theorem supplies
$r\in(\ZZ/M\ZZ)^\times$ with
$r\equiv r_q\pmod q$ for all $q\in\Sigma$.
Any prime $\ell\equiv r\pmod M$ then avoids
$\Sigma$ and satisfies
\[
\left(\frac{D}{q}\right)
=\left(\frac{-2\ell}{q}\right)
=\left(\frac{-2}{q}\right)
 \left(\frac{r_q}{q}\right)=1
\qquad(q\in\Sigma).
\]
Thus every prescribed odd prime splits in $M_D$.

By Proposition~\ref{prop:dyadic-symbol}, choose
$n_s\ge2$ so that complete splitting in $T_{n_s}$
forces $(D,P_D^+(s))_2=1$. The field $T_{n_s}$ is
Galois, ramified only at $2$, and contains
$F=\QQ(\sqrt2)$ because it contains
$\QQ(\zeta_8)$.

To impose the sign condition, consider a split prime
$\mathfrak l\mid\ell$ of $F$ with a totally positive
generator $\pi=A+B\sqrt2$ normalized by
$0<\theta(\mathfrak l)<1/2$. Then
\[
\ell=A^2-2B^2,
\qquad
\frac{\pi}{\pi'}=\varepsilon^{2\theta(\mathfrak l)}.
\]
Solving for the ratio of coefficients gives
\[
\frac BA
=\frac{\varepsilon^{2\theta(\mathfrak l)}-1}
{\sqrt2(\varepsilon^{2\theta(\mathfrak l)}+1)}.
\]
Hence $0<B/A<1/2$ and $B/A\to1/2$ as
$\theta(\mathfrak l)\to(1/2)^-$. By the bounded
real-root construction of
Proposition~\ref{prop:bounded-real-root},
\[
\tau_{A,B}
=-\frac BA+i\frac{\sqrt\ell}{\sqrt2 A},
\qquad |\tau_{A,B}|^2=\frac12,
\qquad \rho_b(D)=S(\tau_{A,B}).
\]
Therefore
\[
\tau_{A,B}\to\frac{-1+i}{2},
\qquad
\rho_b(D)\to-128,
\]
by Lemma~\ref{lem:fricke-real-arc}. Since $s>-128$,
there exists a nonempty open interval
$J\subset(0,1/2)$, sufficiently close to $1/2$,
for which $\theta(\mathfrak l)\in J$ implies
$\rho_b(D)<s$.

Apply Lemma~\ref{lem:angular-equidistribution} with
$T=T_{n_s}$, the odd modulus $M$, the residue class
$r$, and this interval $J$. It supplies infinitely
many rational primes $\ell$ splitting completely
in $T_{n_s}$, satisfying $\ell\equiv r\pmod M$,
and admitting a prime $\mathfrak l\mid\ell$ of
$F$ with $\theta(\mathfrak l)\in J$. Complete
splitting in $\QQ(\zeta_8)\subset T_{n_s}$ gives
$\ell\equiv1\pmod8$. The choice of $n_s$ gives
the dyadic Hilbert-symbol condition, and the
congruence modulo $M$ gives splitting in $M_D$ of
every $q\in\Sigma$.

Finally, the choice of $J$ gives $\rho_b(D)<s$.
Since $s<128<\rho_\infty(D)$, the real-root sign
criterion of Proposition~\ref{prop:real-roots} yields
$P_D^+(s)<0$. All three assertions of the theorem
hold for infinitely many $\ell$.
\end{proof}
\section{Proof of the infinitude theorems}
\label{subsec:reciprocity}

We now combine the auxiliary-prime theorem,
Theorem~\ref{thm:auxiliary-primes}, with the square factorization of
Proposition~\ref{prop:square-mod-ell} and Hilbert reciprocity to produce
supersingular primes outside any prescribed finite set. The method
is a level-$2$ counterpart of the CM-polynomial arguments of Elkies
\cite[\S4]{CM_1989__72_2_165_0} and Jao
\cite[\S4]{Jao2005Supersingular}; its requisite local norm criteria
and reciprocity law were recalled in
\S\ref{subsubsec:cm-hilbert-symbol-background}.

\subsection{CM intersections and supersingular reduction}
\label{subsubsec:reciprocity-cm-intersections}

The key geometric step can be expressed entirely through
the symmetric $j$-invariant formulas in
\S\ref{subsec:fricke-parametrization}. This avoids having to
identify individual lifts of a point from the Fricke quotient after
reduction.

\begin{lemma}
\label{lem:cm-collision-supersingular}
Let $\ell\equiv1\pmod8$ be prime and put $D=-8\ell$.
Let $q$ be an odd rational prime which is inert or ramified
in $M_D$. Let $s\in\QQ\cap\ZZ_q$ be a noncuspidal
parameter, and let $P=(E,C)$ be a point of $X_0(2)$ above $s$,
represented over a number field $F$. Suppose that $E$ has good
reduction at every prime of $F$ above $q$. If
\[
P_D^+(s)\equiv0\pmod q,
\]
then $E$ has supersingular reduction at every prime of $F$ above $q$.
\end{lemma}

\begin{proof}
By Proposition~\ref{prop:class-poly-integral}, the polynomial
$P_D^+$ is monic with integral coefficients, and its roots are the
$S$-coordinates of the distinguished CM points
$P_0=(E_0,C_0)$ of discriminant $D$, as in
Definition~\ref{def:class-polynomial}. Factor $P_D^+$ over an
algebraic closure of $\QQ_q$. Its roots are $q$-integral, so the
assumed congruence implies that some root $\alpha=S(P_0)$ satisfies
\[
\overline\alpha=\overline s
\qquad\text{in }\overline\FF_q.
\]
After finite extensions of the relevant local fields, we may assume
that both marked pairs have good reduction. For the CM pair this
follows from potential good reduction of CM elliptic curves and the
prime-to-$q$ extension of its order-$2$ subgroup; see
\S\ref{subsubsec:cm-deuring-background} and
\cite[\S2, Lem.~2.4]{Jao2005Supersingular}.

Let $j_1,j_2$ be the $j$-invariants of $E$ and $E/C$, and let
$j_{0,1},j_{0,2}$ be those of $E_0$ and $E_0/C_0$.
Because $q\ne2$, the quotient by a cyclic subgroup of order $2$
preserves good reduction. Thus all four $j$-invariants are integral
at the chosen places. The identities
\[
\begin{aligned}
j_1+j_2&=S(P)^2+49S(P)-6656,\\
j_1j_2&=(S(P)+272)^3
\end{aligned}
\]
and the corresponding identities for $P_0$ were established in
\S\ref{subsec:fricke-parametrization}. Reducing them modulo $q$
and using $S(P)=s$ and $\overline\alpha=\overline s$ gives
\[
\begin{aligned}
\overline j_1+\overline j_2
 &=\overline j_{0,1}+\overline j_{0,2},\\
\overline j_1\,\overline j_2
 &=\overline j_{0,1}\,\overline j_{0,2}.
\end{aligned}
\]
Hence the two unordered multisets of roots of the corresponding
monic quadratic polynomials agree:
\[
\{\overline j_1,\overline j_2\}
=\{\overline j_{0,1},\overline j_{0,2}\}.
\]

Since $q$ is nonsplit in $M_D$, Deuring's CM reduction theorem
\cite[Ch.~13, \S4, Thm.~12]{Lang1987} shows that $E_0$ has
supersingular reduction. Its degree-$2$ quotient is also
supersingular, because supersingularity is invariant under isogeny.
Thus both $\overline j_{0,1}$ and $\overline j_{0,2}$ are
supersingular $j$-invariants. The multiset identity shows that
$\overline j_1$ is one of them, and consequently the reduction of
$E$ is supersingular. The same argument applies at every prime of
$F$ above $q$, since the congruence has coefficients in $\FF_q$.
\end{proof}

\subsection{Hilbert reciprocity and the new prime}

\begin{definition}\label{def:reciprocity-class-value}
For a prime $\ell\equiv1\pmod8$ and $s\in\QQ$, put
\[
A_\ell(s)=P_{-8\ell}^+(s).
\]
\end{definition}

\begin{proposition}
\label{prop:reciprocity-new-prime}
Let $s\in\QQ\cap(-128,128)$ be non-CM, and let
$P=(E,C)$ be a geometric point of $X_0(2)$ above $s$,
represented over a number field $F$. Let $\Sigma$ be a finite
set of odd rational primes containing $3$, all odd primes dividing
the denominator of $s$, and all odd rational primes below primes
of bad reduction of $E/F$. Then there exists a rational prime
$q\notin\Sigma\cup\{2\}$ such that $E$ has good supersingular
reduction at every prime of $F$ above $q$.
\end{proposition}

\begin{proof}
By Theorem~\ref{thm:auxiliary-primes}, choose a prime
$\ell\equiv1\pmod8$ outside $\Sigma$ for which, with
$D=-8\ell$ and $A=A_\ell(s)$,
\[
A<0,\qquad (D,A)_2=1,
\]
and every prime of $\Sigma$ splits in $M_D$. The strict inequality ensures that
$A\ne0$, so all Hilbert symbols below are defined.
Because $D<0$ and $A<0$, the real Hilbert symbol is
\[
(D,A)_\infty=-1.
\]
For $p\in\Sigma$, complete splitting in $M_D$ makes $D$ a
square in $\QQ_p$, whence
\[
(D,A)_p=1\qquad(p\in\Sigma).
\]
These facts use the local symbol properties in
\S\ref{subsubsec:cm-hilbert-symbol-background}.

Since $\ell\notin\Sigma$ and $\ell$ is odd, $s$ is
$\ell$-integral and $E$ has good reduction at every prime above
$\ell$. Integrality of $P_D^+$, established in
Proposition~\ref{prop:class-poly-integral}, gives
$A\in\ZZ_\ell$. If $v_\ell(A)>0$, then
$P_D^+(s)\equiv0\pmod\ell$. The prime $\ell$ is ramified
in $M_D$, so Lemma~\ref{lem:cm-collision-supersingular}
produces good supersingular reduction above $\ell$, as required.

We may therefore assume $v_\ell(A)=0$. By
Proposition~\ref{prop:square-mod-ell} and
Definition~\ref{def:square-root-mod-ell},
\[
P_D^+(X)\equiv R_D(X)^2\pmod\ell.
\]
Evaluating at $s$ shows that the reduction of the
$\ell$-adic unit $A$ is a nonzero square. Since
$v_\ell(D)=1$, the extension
$\QQ_\ell(\sqrt D)/\QQ_\ell$ is ramified quadratic.
Corollary~\ref{cor:ramified-quadratic-norms} now gives
\[
(D,A)_\ell=1.
\]

Hilbert reciprocity, recalled in
\S\ref{subsubsec:cm-hilbert-symbol-background} and proved in
\cite[Ch.~III, \S2.1, Thm.~3]{SerreCourseArithmetic}, asserts
that
\[
\prod_{v\le\infty}(D,A)_v=1.
\]
The factor at infinity is $-1$, whereas those at $2$, at
$\ell$, and at every prime of $\Sigma$ are $+1$. Thus there
is a finite prime
\[
q\notin\Sigma\cup\{2,\ell\}
\qquad\text{with}\qquad (D,A)_q=-1.
\]
As $q\nmid D$, the quadratic algebra
$\QQ_q(\sqrt D)$ is either split or an unramified quadratic
field. The nontrivial Hilbert symbol excludes the split case.
Therefore $q$ is inert in $M_D$, and
Corollary~\ref{cor:unramified-quadratic-norms} yields
\[
v_q(A)\equiv1\pmod2.
\]
Since $q\notin\Sigma$, the parameter $s$ is $q$-integral
and $E$ has good reduction at every prime of $F$ above $q$.
Proposition~\ref{prop:class-poly-integral} gives
$A=P_D^+(s)\in\ZZ_q$, so its odd valuation is positive:
\[
P_D^+(s)\equiv0\pmod q.
\]
Applying Lemma~\ref{lem:cm-collision-supersingular} at the
inert prime $q$ proves the assertion.
\end{proof}

\subsection{Infinitude for imaginary-quadratic parameters}
\label{subsubsec:imaginary-global}

\begin{proof}[Proof of Theorem~\ref{thm:imaginary-supersingular}]
Let $\mathcal T$ be any finite set of primes of $F$. Choose
a finite set $\Sigma$ of odd rational primes containing
all odd primes dividing the denominator of $s$, all odd primes lying
below primes of bad reduction of $E$, and the odd residue
characteristics of all primes in $\mathcal T$.
By Proposition~\ref{prop:reciprocity-new-prime}, there is a
rational prime $q\notin\Sigma\cup\{2\}$ such that $E$ has good
supersingular reduction at every prime above $q$. None of those
primes belongs to $\mathcal T$. Since $\mathcal T$ was arbitrary,
the set of good supersingular primes of $E/F$ is infinite.
\end{proof}

\subsection{Application to quadratic $\QQ$-curves}
\label{subsubsec:qcurve-global}

\begin{proof}[Proof of Theorem~\ref{thm:prime-2-supersingular}]
Let $K/\QQ$ be quadratic, and let $E/K$ be a non-CM
quadratic $\QQ$-curve of degree $2$. By definition there is a
cyclic isogeny of degree $2$ from $E$ to its nontrivial Galois
conjugate. By Definition~\ref{def:qcurve-fricke-data} and
Lemma~\ref{lem:qcurve-fricke-descent}, the marked point
$P_\phi\in X_0(2)(K)$ has rational non-CM Fricke coordinate
$s_\phi$.

If $K$ is real quadratic, Elkies' theorem
\cite[\S0, Theorem]{CM_1989__72_2_165_0}
states that an elliptic curve over a number field admitting a
real embedding has a prime of supersingular reduction outside
any prescribed finite set. It follows immediately that $E/K$
has infinitely many primes of good supersingular reduction.

If $K$ is imaginary quadratic,
Lemma~\ref{lem:qcurve-fricke-descent} gives
$s_\phi\in\QQ\cap(-128,128)$. Theorem~\ref{thm:imaginary-supersingular}
then applies directly to the pair $(E,C_\phi)$ over $K$ and yields
infinitely many primes of good supersingular reduction. The two
cases exhaust the quadratic extensions of $\QQ$ and prove
the theorem.
\end{proof}

\printbibliography
\end{document}